\documentclass[11pt,a4paper]{article}
\usepackage[T1]{fontenc}
\usepackage{lmodern,amsmath,amssymb,amsthm}
\usepackage[a4paper,margin=28mm]{geometry}
\usepackage{microtype,enumitem,booktabs}
\usepackage[hidelinks,hypertexnames=false]{hyperref}
\usepackage{authblk}

\newtheorem{theorem}{Theorem}
\newtheorem{lemma}[theorem]{Lemma}
\newtheorem{proposition}[theorem]{Proposition}
\newtheorem{corollary}[theorem]{Corollary}
\theoremstyle{definition}
\newtheorem{definition}[theorem]{Definition}
\theoremstyle{remark}
\newtheorem*{remark}{Remark}

\newcommand{\nats}{\mathbb{N}}
\newcommand{\rats}{\mathbb{Q}}
\newcommand{\ints}{\mathbb{Z}}
\newcommand{\GG}{\mathbf{G}}
\newcommand{\Div}{\mathbin{\mathrm{div}}}
\newcommand{\Sec}[1]{\S\,{#1}}
\newcommand{\Sez}[1]{\Sec{\ref{#1}}}
\newcommand{\conj}{\:\mbox{\it\footnotesize\&}\:}
\newcommand{\Lem}[1]{Lemma~\ref{#1}}

\newcommand{\cut}{\mathcal{K}}

\usepackage{setspace}

\newif\ifreviewlayout

\ifreviewlayout
\else
\fi

\title{\LARGE On the complexity of finite-fold and singlefold\\ Diophantine representations of exponentiation}

\author[1]{Domenico Cantone}
\author[2]{Eugenio G. Omodeo}

\affil[1]{Department of Mathematics and Computer Science, University of Catania, Italy\\
\texttt{cantone@dmi.unict.it}\quad \href{https://orcid.org/0000-0002-1306-1166}{ORCID: 0000-0002-1306-1166}}

\affil[2]{Department of Mathematics, Computer Science and Geosciences, University of Trieste, Italy\\
\texttt{eugenio.omodeo@units.it}\quad \href{https://orcid.org/0000-0003-3917-1942}{ORCID: 0000-0003-3917-1942}}

\date{}
\hypersetup{pdftitle={On the complexity of finite-fold and singlefold Diophantine representations of exponentiation},pdfauthor={Domenico Cantone and Eugenio G. Omodeo}}
\begin{document}
\maketitle
\enlargethispage{\baselineskip}

\begin{abstract}
We construct two systems of polynomial equations over the natural numbers representing exponentiation $c=b^n$ with variable base $b\geqslant2$: the first is finite-fold, with five equations in eleven auxiliary unknowns, and the second singlefold, with six equations in twelve. Both have maximum total degree five, including the parameters. Combined with Matiyasevich's singlefold exponential Diophantine representation theorem, the second yields a new proof that every listable set admits a singlefold Diophantine representation.

We compare two Lucas terms of the same index with parameters $2+bu$ and $2+u$, where $u=2^{16}(c+n+1)$. A corrected comparison tests the proposed power and bounds the admissible indices of multiples of $(4,5)$ on $y^2=x^3-15x+21$. An identity involving three consecutive numerators of their abscissae lets us select a unique index using only two reduced abscissae.

We count the witnesses of the first system to within one without evaluating the Lucas terms, give sufficient conditions for an exact count, and determine the asymptotic growth of their number. We also give two growth conditions under which a Diophantine relation yields a representation of exponentiation, with an explicit bijection from admissible witnesses of that relation to witnesses of exponentiation, and conditions under which elliptic curves yield such relations.
\end{abstract}



\section{Introduction}

Davis, Matiyasevich and Robinson~\cite[\Sec{3}]{DMR1976} asked whether exponentiation admits a Diophantine representation with finitely many witnesses for each true instance, and whether one can require exactly one witness. OpenAI~\cite{OpenAI2026} gives a proof of Matiyasevich's singlefold conjecture and hence also of its finite-fold counterpart. We consider the number of auxiliary unknowns and the maximum total degree of the equations needed to represent exponentiation under each of these requirements.

By a \emph{witness} we mean a solution over $\nats=\{0,1,\ldots\}$ in \emph{all} the auxiliary unknowns, with the parameters fixed. A Diophantine representation is \emph{finite-fold} if each true instance has a positive finite number of witnesses, and \emph{singlefold}, or \emph{univocal}, if it has exactly one. In either case a false instance has none.

\begin{theorem}\label{thm:power}
The relation
\[
  \{(b,n,c)\in\nats^3:b\geqslant2,\ c=b^n\}
\]
has a finite-fold representation by five polynomial equations in eleven auxiliary unknowns and a singlefold representation by six polynomial equations in twelve auxiliary unknowns. In both systems the maximum total degree, including the parameters, is five. Each system can be replaced by one equation of degree ten with the same witnesses.
\end{theorem}

These complexity bounds concern exponentiation itself. Both systems enforce the restriction $b\geqslant2$; the number of witnesses of the first is unbounded even for $n=2$. We give the systems in \Sez{systems} and prove the theorem in \Sez{proof}.

Matiyasevich~\cite[Basic Theorem]{Mat1974} proved that every listable predicate has a singlefold exponential Diophantine representation. For a listable set $S\subseteq\nats$, one can arrange that the only exponential condition is $z=2^y$ \cite[formula~(14)]{Mat1974}. It therefore suffices to replace this condition by a polynomial system in which each pair $(y,2^y)$ extends to exactly one solution and no other pair extends to a solution. The second system of Theorem~\ref{thm:power}, with $b=2$, has this property. We thus obtain a new proof that every listable set has a singlefold Diophantine representation (Corollary~\ref{cor:listable}).

The Diophantineness of exponentiation, first established in~\cite{Mat1970}, gives no control over multiplicity: even for the graph of a function, each true instance may have infinitely many witnesses. Appendix~\ref{app:classical} illustrates this with the classical Lucas construction. For the role of multiplicities in effectivity and in the representation of listable sets, see~\cite{CCFO2021,Mat1974,Mat2006,Mat2010}.

Without a restriction on multiplicities, four unknowns suffice. Indeed, let $\pi(x,y)=(x+y)^2+x$ and put $\tau(b,n,c)=\pi(\pi(b,n),c)$. Since $x+y=\lfloor\sqrt{\pi(x,y)}\rfloor$, the value of $\pi(x,y)$ determines $x$ and $y$. Thus $\tau$ is injective, and $b\geqslant2\conj c=b^n$ holds if and only if $\tau(b,n,c)$ belongs to the listable set
\[
 A=\{\tau(b,n,b^n):b,n\in\nats,\ b\geqslant2\}.
\]
By Sun and Xie~\cite[Theorem~1.1 and Proposition~9.4]{SX2026}, membership in $A$ admits a Diophantine representation over $\nats$ in four unknowns. Substituting $\tau(b,n,c)$ for its parameter introduces no further unknowns. In the proof of their Proposition~9.4, once the slow scale is fixed, the fast index can be taken arbitrarily large. The corresponding values of their unknown $x$ are unbounded even for a fixed true instance. Already Matiyasevich and Robinson~\cite[Theorem~5]{MR1975} defined $y=x^n$ with five unknowns, likewise without control of the number of witnesses.

The starting point of our proof is another argument of Matiyasevich~\cite[\Sec{4.1}]{Mat1974}, who recovers a power by integer division of two Pell values of the same index. For the power $b^c$, the index is $c+1$ and the parameters are $by+1$ and $y$. Congruences modulo $by$ and $y-1$ determine the indices once the values are bounded by the very power $2^y$ retained in the exponential representation~\cite[\Sec{4.2}]{Mat1974}. OpenAI~\cite[Secs.~4--5]{OpenAI2026} adapted this construction, as presented in~\cite[\Sec{6}]{CCO2024}, using the parameters $by$ and $y$ and deriving the bound from rational points on the rank-one curve $y^2=x^3-25x$. In~\cite{CO2026} we used the torsion-free curve $y^2=x^3-74$. We also showed there how the witnesses of a growth relation which admit the two Pell values correspond bijectively to the witnesses of the resulting power equation \cite[Theorem~8.2]{CO2026}.

We use the parameters $2+bu$ and $2+u$, where $u=2^{16}(c+n+1)$, which we call the \emph{scale}. The two Lucas terms of index $n+1$ are congruent to $n+1$ modulo $u$. Subtracting this residue from each term and dividing by $u$, we obtain two integers $q,t$. For $n\geqslant 2$ their leading terms in $u$ are $b^nu^{n-1}$ and $u^{n-1}$. At this scale the first-order error in $q/t$ may exceed one. The correction uses the predecessor of the first Lucas term and the relation between $u$ and the proposed value $c$. Matiyasevich and Robinson~\cite[\Sec{4}]{MR1975} already use a scale of low degree that depends on the proposed value, and exclude a shifted index by the very comparison that recognizes the power, without a separate bound.

The two predecessors of the second Lucas term enter the expression for a threshold $\mathcal{R}$ for the ratios $\rho_m=W_{m+1}/W_m$, where $W_m$ is the numerator of the abscissa of $m\GG$, $\GG=(4,5)$ being a generator of the group of rational points on $y^2=x^3-15x+21$. Each witness corresponds to one index satisfying $W_m\geqslant t+5$ and $\rho_m<\mathcal{R}$. Both $W_m$ and $\rho_m$ increase strictly for positive $m$. Thus the first inequality excludes an initial segment and the second imposes a finite upper bound on the admissible indices. We select the last by requiring $\mathcal{R}\leqslant\rho_{m+1}$. The elliptic-curve properties needed for Theorem~\ref{thm:power} are collected in Proposition~\ref{arith}; its proof in Appendix~\ref{app:curve} may be deferred on a first reading.

The proof of Theorem~\ref{thm:power} occupies Sections~\ref{systems}--\ref{proof} and Appendix~\ref{app:curve}, except for the last part of the appendix, \emph{Two consecutive duplications}. The equations are given in \Sez{systems}; Sections~\ref{sec:lucas}--\ref{selection} determine the Lucas indices, and \Sez{proof} completes the proof and establishes the unboundedness of the number of witnesses of the first system. In \Sez{sec:consequences} we derive the singlefold representation of every listable set, treat the bases zero and one, and compare the numbers of unknowns. Section~\ref{multiplicity} estimates the number of witnesses without evaluating the Lucas terms and gives sufficient conditions for an exact count.

Sections~\ref{sec:cutoff} and~\ref{sec:general}, which give an independent reduction of exponentiation, can be read independently of \Sez{multiplicity}. In \Sez{sec:cutoff} we isolate two growth conditions on a Diophantine relation, called a cutoff relation, which suffice to bound the Lucas indices. The resulting bijection between admissible witnesses of the cutoff relation and witnesses of the power transfers finite-foldness, and also singlefoldness if the cutoff relation is the graph of a partial function. The same section lowers the exponent of the scale needed in the earlier Pell construction. Here the scale alone determines the available bounds, whereas the threshold $\mathcal{R}$ of Theorem~\ref{thm:power} depends also on the Lucas terms and their predecessors. This is why the latter construction can use the same unknowns to test the power and select the index. Section~\ref{sec:general} obtains cutoff relations from elliptic curves by direct selection of the index. Appendix~\ref{app:square} contrasts this selection with that of a square index~\cite{OpenAI2026,CO2026}; Appendix~\ref{app:classical} illustrates infinite witness multiplicity in a classical Lucas construction.

\section{The two systems}\label{systems}

We denote by $\mathcal{F}$ the finite-fold system of Theorem~\ref{thm:power} and by $\mathcal{S}$ the singlefold one. Their parameters are $b,n,c\in\nats$. Following~\cite{MR1975}, in this section we use lowercase Latin letters for natural-number unknowns and uppercase letters for integer-valued expressions, which need not be nonnegative. The unknowns of $\mathcal{F}$, all ranging over $\nats$, are
\[
 q,t,p,\ell,\quad a,\mathring d,\mathring e,g,\quad i,j,\quad h.
\]
The system $\mathcal{S}$ has one more unknown $w\in\nats$. Put $B=2^{16}$ and use the following polynomial abbreviations.
\[
\begin{gathered}
 N=n+1,\quad u=B\cdot(c+n+1),\quad K=p+\ell+2-b,\\
 f_1=N+uq,\quad f_2=N+ut,\quad T_1=t-\ell,\quad T_2=(u+2)T_1+n-t,\\
 A=B\cdot\big(q-ct-2n(q-K)\big)+2nt,\\
 U=B^2\cdot\big(t^2+1-(c-1-n(b-1))^2\big)-8A^2,\qquad V=B^2\cdot(1+T_1T_2),\\
 Y=t+5+a,\quad Z=Y+1+g,\quad d=1+\mathring d,\quad e=1+\mathring e,\\
 C=Ye+Zd,\quad M=de,\qquad P(X,s)=16X^2+36Xs-111s^2 .
\end{gathered}
\]
No sign condition is imposed on the expressions $K,T_1,T_2$. The ring denotes subtraction of one: thus $\mathring d=d-1$ and $\mathring e=e-1$. The equations of $\mathcal{F}$ are
\begin{align}
 2K+uK^2&=bf_1(f_1-1-uK),\label{first}\\
 2\ell+u\ell^2&=f_2(f_2-1-u\ell),\label{second}\\
 Ci+Mj&=(C-1)(M-1),\label{cert}\\
 (Y-4d)^2Z^2&-2(4Y^2+Yd-18d^2)Ze+P(Y,d)e^2=0,\label{biq}\\
 2048\,YU&=ZV+1+h.\label{test}
\end{align}
To obtain $\mathcal{S}$ we adjoin
\begin{equation}\label{single}
 (P(Z,e)-Z^2)V=Z(1+h)+w.
\end{equation}
After substitution the degrees are, respectively, $5,4,4,4,5,5$. Indeed, $A,T_2$ have degree two, $V$ degree three and $U$ degree four. In either system, summing the squares of the differences between the two sides gives an equation of degree ten.

\subsection*{The role of the equations}
Equations \eqref{first} and \eqref{second} use four unknowns to specify two pairs of consecutive Lucas terms, with $f_1$ and $f_2$ as their larger terms. Writing $f_1=N+uq,\ f_2=N+ut$ fixes their indices only modulo $u$. The choice $K=p+\ell+2-b$ will exclude the bases zero and one.

The next six unknowns encode two reduced fractions $Y/d,Z/e$. Equation~\eqref{cert} is solvable in $i,j$, and then uniquely, exactly when $C$ and $M$ are coprime; this ensures that both fractions are in lowest terms (\Lem{cop}). Together with \eqref{biq} and $Z>Y\geqslant5$, it identifies the fractions as the abscissae of $m\GG,(m+1)\GG$, where $\GG=(4,5)$ and $m\geqslant2$ (\Lem{pair}). Thus $a$ records the excess of $W_m$ over $t+5$.

The eleventh unknown $h$ relates the Lucas terms to the two abscissae. Once $V>0$ has been established, equation~\eqref{test} expresses the strict inequality $\rho_m<2048\,U/V$, since $1+h=2048\,YU-ZV$. In particular, $U>0$. We first bound $2048\,U/V$ for every solution, allowing the two Lucas indices to vary independently in their residue classes. This bound forces both indices to equal $N$ (\Lem{bounds}). Only at this stage do we deduce from $U>0$ that $c=b^n$ (\Sez{proof}).

The last comparison involves $W_{m+2}$. By the identity $YW_{m+2}=P(Z,e)$ we can dispense with a third abscissa. Using $h$ again in \eqref{single} avoids the product $YZU$ of degree six. Only $w$ has to be added.

\section{Lucas sequences and the equation \texorpdfstring{$x^2-axy+y^2=1$}{x\^{}2-axy+y\^{}2=1}}\label{sec:lucas}

For an integer $a\geqslant3$, let
\begin{equation}\label{eq:rec}
  s_0(a)=0,\qquad s_1(a)=1,\qquad s_{i+2}(a)=a\,s_{i+1}(a)-s_i(a).
\end{equation}
This is the Lucas sequence of the first kind with parameters $a$ and $1$ \cite{Lucas1878}, and it is strictly increasing. We use the equation
\begin{equation}\label{eq:form}
  x^2-axy+y^2=1 .
\end{equation}

\begin{lemma}\label{lem:vieta}
Let $a\geqslant3$. The solutions $(x,y)\in\nats^2$ of \eqref{eq:form} with $x\geqslant y$ are exactly the pairs $(s_i(a),s_{i-1}(a))$, $i\geqslant1$. Hence, for $f\geqslant1$ and $h\in\nats$,
\begin{equation}\label{eq:fh}
  f^2-af(f-h)+(f-h)^2=1
\end{equation}
holds if and only if $f=s_i(a)$ and $h=s_i(a)-s_{i-1}(a)$ for some $i\geqslant1$. In particular $h$ is determined by $f$.
\end{lemma}

\begin{proof}
Writing $F(x,y)=x^2-axy+y^2$, we have $F(ay-x,y)=F(x,y)$. Hence $F(s_{i+1},s_i)=F(s_i,s_{i-1})$ for $i\geqslant1$, and $F(s_1,s_0)=1$.

Conversely, let $(x,y)$ be a solution with $x\geqslant y$. Then $x\neq y$, since $x^2(2-a)=1$ is impossible. If $y=0$, then $(x,y)=(1,0)=(s_1,s_0)$. If $y\geqslant1$, the other root of $X^2-ayX+y^2-1=0$ is $x'=ay-x=(y^2-1)/x$. The first expression shows that $x'$ is an integer. The second gives $0\leqslant x'\leqslant(y^2-1)/y<y$. Thus $(y,x')$ is a solution of the same kind with a smaller second entry, and $(x,y)=(ay-x',y)$. By induction on $y$, $(y,x')=(s_{i-1},s_{i-2})$ for some $i\geqslant2$, whence $(x,y)=(s_i,s_{i-1})$ by \eqref{eq:rec}.

For \eqref{eq:fh}, suppose first that $h\leqslant f$. The first part applies with $x=f$ and $y=f-h$. Strict increase of the sequence ensures that $f$ determines $i$. If $h>f$, then $y=f-h<0$ and the left-hand side is $f^2+af|y|+y^2\geqslant1+3+1>1$.
\end{proof}

\noindent Matiyasevich proves the first part of \Lem{lem:vieta} by the same descent~\cite[\Sec{2.1}]{Mat1993} (see also~\cite[\Sec{3.3}]{Mat2000}). In his notation $\alpha_b(n)$, the subscript $b$ corresponds to our parameter $a$, so $\alpha_b(n)=s_n(b)$. We reserve $b$ for the base of a power.

\noindent By symmetry $f=s_i$, $i\geqslant1$, has two partners, $s_{i-1}$ and
$s_{i+1}$. The inequality $y<x$ in \cite[(2.1.16)]{Mat1993} distinguishes
them. In~\eqref{eq:fh} a partner of $f$ is written as $f-h$ with
$h\in\nats$, a form that only $s_{i-1}$ has. Thus the condition
$h\geqslant0$ takes the place of $y<x$, which would otherwise require a
further unknown.

We use (F1) and (F2) below to determine the two indices. The quotient formula (F3) is used in the independent reduction of \Sez{sec:cutoff}.

\begin{proposition}\label{prop:lucas}
Write $x\Div y=\lfloor x/y\rfloor$ for $y>0$. For $a\geqslant3$ and $i,b,n,c\in\nats$, the following properties hold.
\begin{description}[leftmargin=3.2em,labelwidth=2.6em]
  \item[(F1)] (\emph{growth bounds}) $(a-1)^i\leqslant s_{i+1}(a)\leqslant a^i$.
  \item[(F2)] (\emph{congruence}) $s_i(a)\equiv i\pmod{a-2}$.
  \item[(F3)] (\emph{quotient formula}) $b\geqslant1\conj a-1>n(c+1)$ yields $c=b^n\iff c=s_{n+1}(ba)\Div s_{n+1}(a)$.
\end{description}
\end{proposition}

\begin{proof}
\emph{(F1).} Put $R_i(a)=s_{i+1}(a)/s_i(a)$ for $i\geqslant1$. By \eqref{eq:rec}, $R_1(a)=a$ and $R_{i+1}(a)=a-1/R_i(a)$, so by induction $a-1\leqslant R_i(a)\leqslant a$ (as $R_i(a)\geqslant1$, $0<1/R_i(a)\leqslant1$). Since $s_1(a)=1$, the product telescopes:
\[
  s_{i+1}(a)=s_1(a)\cdot\frac{s_2(a)}{s_1(a)}\cdots\frac{s_{i+1}(a)}{s_i(a)}
  =R_1(a)\cdots R_i(a),
\]
a product of $i$ factors, each in $[a-1,a]$.

For \emph{(F2)}, reducing \eqref{eq:rec} modulo $a-2$ gives $s_{i+2}-s_{i+1}\equiv s_{i+1}-s_i$. All successive differences are therefore congruent to $s_1-s_0=1$.

To prove \emph{(F3)}, consider the rational quotient
\[
 T=\frac{s_{n+1}(ba)}{s_{n+1}(a)}
   =\prod_{i=1}^{n}\frac{R_i(ba)}{R_i(a)} .
\]
For $n=0$ the empty product is $1$, as required. For $n>0$ we first show that replacing $a$ by $ba$ multiplies each ratio by at least $b$. Equality holds for the first ratio. Assuming $R_i(ba)\geqslant bR_i(a)$, we obtain
\[
  R_{i+1}(ba)-b\,R_{i+1}(a)=\frac{b}{R_i(a)}-\frac1{R_i(ba)}
  \geqslant\frac{b}{R_i(a)}-\frac1{b\,R_i(a)}\geqslant0 .
\]
We also have $R_i(ba)/R_i(a)\leqslant ba/(a-1)$. On putting $z=1/(a-1)$ and multiplying the bounds for the individual ratios, we obtain $b^n\leqslant T\leqslant b^n(1+z)^n$. The hypothesis on $a$ gives $nz<1$. Since $\binom nj\leqslant n^j$, the binomial expansion yields
\[
 (1+z)^n-1\leqslant\sum_{j=1}^n(nz)^j\leqslant\frac{nz}{1-nz}.
\]
It follows that
\[
  0\leqslant T-b^n\leqslant\frac{n\,b^n}{a-1-n}.
\]
If $c=b^n$, the right-hand side is $nc/(a-1-n)<1$, so $\lfloor T\rfloor=c$. If $c=\lfloor T\rfloor$, then $c\geqslant b^n$ (since $T\geqslant b^n$), the same bound applies with $b^n\leqslant c$, and again $\lfloor T\rfloor=b^n$.
\end{proof}

\noindent For (F1) and (F2) see~\cite[Chapter~2]{Mat1993} and, for (F1), also~\cite[Lemma~4.1(iii)]{Sun2021}. Matiyasevich~\cite[\Sec{2.4}]{Mat1993} recovers $b^n$ by dividing $s_{n+1}(bx+4)$ by $s_{n+1}(x)$ for sufficiently large $x$. The shift, which also accommodates $b=0$, allows one to deduce the lower estimate from (F1). For $b\geqslant1$ the comparison of consecutive ratios dispenses with the shift. Indeed, for $a=2u$, $b\geqslant2$, the estimate for $T$ and the use of the proposed quotient $c$ in the error bound are precisely those of~\cite[Lemma~5.1 and (23)]{OpenAI2026}, since $s_i(2u)$ is the $i$-th Pell ordinate with parameter $u$.

\section{Two abscissae and three consecutive numerators}\label{points}

Let $\mathcal{E}$ be the curve $y^2=F_0(x)=x^3-15x+21$. Write $x(m\GG)=W_m/d_m$ in lowest terms, $d_m>0$, for $m\in\ints\setminus\{0\}$. We shall use the following facts, proved in Appendix~\ref{app:curve}. Here and below, $\log$ denotes the natural logarithm.

\begin{proposition}\label{arith}
The group $\mathcal{E}(\rats)$ is infinite cyclic with generator $\GG=(4,5)$. All its affine points have abscissa greater than $2.6$. For some $1.31<\alpha<1.46$ one has
\[
 \log W_m=\alpha m^2+\varepsilon_m,\qquad
 -0.069<\varepsilon_m<0.071.
\]
\end{proposition}

The bounds in \eqref{fine}, proved at the end of Appendix~\ref{app:curve}, refine both estimates of Proposition~\ref{arith}.

In particular $W_{-m}=W_m$, $W_1=4$, $W_2=289$ and, for $m\geqslant1$,
\begin{equation}\label{ratio}
 \rho_m=\frac{W_{m+1}}{W_m},\qquad
 |\log\rho_m-\alpha(2m+1)|<0.140 .
\end{equation}
Thus $W_m$ increases strictly for positive $m$, and so does $\rho_m$, since $\log\rho_{m+1}-\log\rho_m>2\alpha-0.280$.

\subsection*{One coprimality condition}
For coprime $C,M>1$, the largest integer not of the form $Ci+Mj$, $i,j\in\nats$, is $CM-C-M$ \cite[Chapter~2]{Ramirez2005}. The next integer, $(C-1)(M-1)$, has a unique representation. The proof also covers the case in which either integer is one. For a different singlefold specification of coprimality see~\cite[\Sec{2}]{CCO2024}.

\begin{lemma}\label{cop}
For positive integers $C,M$, equation~\eqref{cert} has exactly one solution $(i,j)\in\nats^2$ if $\gcd(C,M)=1$, and none otherwise.
\end{lemma}
\begin{proof}
If $r$ divides both $C$ and $M$, then \eqref{cert} gives $0\equiv(C-1)(M-1)\equiv1\pmod{r}$, whence $r=1$. Conversely, suppose $C,M$ are coprime. If $M=1$, then $i=j=0$. Otherwise let $1\leqslant k<M$ satisfy $Ck\equiv1\pmod M$. Then
\[
 i=k-1,\qquad j=C-1-(Ck-1)/M
\]
satisfy the equation. Both are nonnegative, since $0\leqslant(Ck-1)/M<C$ and the quotient is an integer. In any solution $Ci\leqslant(C-1)(M-1)<C(M-1)$, so the congruence $C(i+1)\equiv1\pmod M$ determines $i$, and hence $j$.
\end{proof}

Here $C>0$ since $Y,d,e\geqslant1$ and $Z\geqslant0$. Reduction of $Ye+Zd$ modulo the prime divisors of $de$ gives
\[
 \gcd(C,M)=1\iff
 \gcd(Y,d)=\gcd(Z,e)=\gcd(d,e)=1 .
\]
Moreover, if the two fractions are reduced and satisfy~\eqref{biq}, a prime dividing both denominators would divide $Y^2Z^2$, which is impossible. Thus in the presence of~\eqref{biq} the last coprimality requirement is automatic for reduced fractions.

\subsection*{The order of the points}
\begin{lemma}\label{pair}
Let $Y,d,e\geqslant1$, $Z>Y$, and $Y\ne4$. Equations~\eqref{cert} and~\eqref{biq} admit $i,j\in\nats$ if and only if
\[
 (Y,d,Z,e)=(W_m,d_m,W_{m+1},d_{m+1})
\]
for some $m\geqslant2$. In this case $m,i,j$ are unique and
\begin{equation}\label{product}
 P(Y,d)=W_{m-1}W_{m+1}.
\end{equation}
\end{lemma}

\begin{proof}
Put $\xi=Y/d,\ \zeta=Z/e$. Dividing the left side of \eqref{biq} by $d^2e^2$ gives
\[
 \Phi(\xi,\zeta)=(\xi-4)^2\zeta^2-2(4\xi^2+\xi-18)\zeta
                 +16\xi^2+36\xi-111 .
\]
Suppose first that \eqref{cert} and~\eqref{biq} hold. By \Lem{cop} and the coprimality criterion above, both fractions are reduced. Thus $\xi=4$ would give $d=1$ and $Y=4$, contrary to hypothesis. With $A_0=(\xi-4)^2$, $B_0=4\xi^2+\xi-18$, we have
\[
 (B_0-A_0\zeta)^2-100F_0(\xi)=A_0\Phi(\xi,\zeta).
\]
Since $\Phi(\xi,\zeta)=0$, the ordinate $y=(B_0-A_0\zeta)/10$ gives a point $R=(\xi,y)$ on $\mathcal{E}$, and
\[
 x(R+\GG)=\frac{(y-5)^2}{(\xi-4)^2}-\xi-4=\zeta.
\]
By Proposition~\ref{arith}, $R=m\GG$ with $|m|\geqslant2$. Since $m<0$ would give $Z<Y$, we have $m\geqslant2$.

Conversely, for $R=m\GG$, $m\geqslant2$, the addition formula gives $\Phi(x(R),x(R+\GG))=0$. Thus the reduced fractions satisfy \eqref{biq} and, by the coprimality criterion and \Lem{cop}, admit a unique pair $i,j$ satisfying~\eqref{cert}.

Strict increase of $W_m$ makes $m$ unique. For~\eqref{product}, the addition formula applied to $R$ and $-R$ gives $x((m\pm1)\GG)$ as the roots of
\[
 (Y-4d)^2 T^2-2(4Y^2+Yd-18d^2)T+P(Y,d).
\]
They are distinct, since equality would imply $2\GG=\mathcal{O}$ or $2R=\mathcal{O}$. The polynomial is primitive. Indeed, any prime dividing all three coefficients would give $Y\equiv4d$ modulo that prime, and would therefore divide both $100d^2$ and $289d^2$, though it cannot divide $d$. By Gauss's lemma, $(eT-Z)(d_{m-1}T-W_{m-1})$ is also primitive. The two polynomials have the same roots and positive leading coefficients, so they coincide. Comparing constant terms gives~\eqref{product}.
\end{proof}

\section{Determining the Lucas indices}\label{selection}

The congruences implicit in \eqref{first} and \eqref{second} allow either index to increase by a multiple of $u$. To exclude these shifts, we first establish the estimate $t^2+1<16u^3(1+T_1T_2)$, which holds even if $T_1$ or $T_2$ vanishes. We then use it to bound the elliptic numerator $Y$ and, in turn, both Lucas terms. The parameters $b,n,c$ are arbitrary here; in particular, we do not assume $c=b^n$, although $c$ enters the bounds through $u$ and $A$.

\begin{lemma}\label{bounds}
In every solution of $\mathcal{F}$ we have $b\geqslant 2$, $V>0$, $U>0$ and
\[
 (f_1,f_1-1-uK)=(s_N(2+bu),s_{N-1}(2+bu)),\qquad
 (f_2,f_2-1-u\ell)=(s_N(2+u),s_{N-1}(2+u)).
\]
\end{lemma}
\begin{proof}
If $b=0$, then $K\geqslant 2$, contrary to \eqref{first}. For either $(s,\bar q,j_0)=(b,q,K)$ or $(1,t,\ell)$, put $x=N+u\bar q,\ z=x-1-uj_0,\ a_s=2+su$. We have
\[
 x^2-a_sxz+z^2-1=u(2j_0+uj_0^2-sxz)=0.
\]
Since $x\geqslant 1$, a negative $z$ is impossible. By \Lem{lem:vieta} the terms are consecutive. By (F2), $s_r(a_s)\equiv r\pmod u$. If $z$ were the successor of $x$, we would have $x-z\equiv-1\pmod u$, whereas $x-z=1+uj_0\equiv1\pmod u$ and $u\geqslant2^{16}$. The argument uses no assumption on the sign of $K$. Hence
\[
 x=s_r(a_s),\quad z=s_{r-1}(a_s),\quad r\equiv N\pmod u,
\]
where the two indices may differ. As $1\leqslant N<u$ and $r\geqslant1$, we have $r\geqslant N$. Since $z=n+u(\bar q-j_0)$ and $n<u$, we have $\bar q-j_0\geqslant 0$. The recurrence gives $x\geqslant(a_s-1)z\geqslant (u+1)z$, so $u(u+1)(\bar q-j_0)\leqslant u\bar q+1-un$, whence, by integrality,
\begin{equation}\label{pre}
 0\leqslant (u+1)(\bar q-j_0)\leqslant \bar q.
\end{equation}

For the second pair, $s_{r-1}(u+2)=n+uT_1$. If $r=1$, then $n=t=T_1=T_2=0$. Otherwise
\[
 s_{r-2}(u+2)=(u+2)(n+uT_1)-f_2=n-1+uT_2 .
\]
Since $n-1<u$, nonnegativity gives $T_2\geqslant0$. Moreover $n-1+uT_2<n+uT_1$, so $T_2\leqslant T_1$ by integrality. In particular $V>0$. The recurrence gives
\[
 t\leqslant (u+2)(1+T_1),\qquad T_1\leqslant (u+2)(1+T_2).
\]
The second inequality follows from $s_{r-1}\leqslant (u+2)s_{r-2}+1$ when $r\geqslant 2$. If $T_2=0$, then $r\leqslant 3$, since $s_2(u+2)>u$. Thus $r=N$ and $t$ is $0,1$ or $u+4$. If $T_2\geqslant 1$, then
\[
 \frac{t^2+1}{1+T_1T_2}\leqslant 4(u+2)^2\frac{T_1}{T_2}+1
 \leqslant 8(u+2)^3+1<16u^3 .
\]
The last inequality uses $u\geqslant2^{16}$. For $T_2=0$ the denominator is one and $t\leqslant u+4$, so the same bound holds.

Since $Z>Y\geqslant 5$, \Lem{pair} gives $Y=W_m,\ Z=W_{m+1}$ with $m\geqslant 2$. Put $\mathcal{R}=2048\,U/V$. Equation~\eqref{test} gives
\[
 1+h=YV\cdot(\mathcal{R}-\rho_m),\qquad
 \rho_m<\mathcal{R}\leqslant 2048\,\frac{t^2+1}{1+T_1T_2}<32768u^3<u^4 .
\]
In particular $U>0$. Let $\lambda=\log u>11$. By \eqref{ratio}, $\log\rho_m>2\alpha m$, so $\alpha m<2\lambda$ and $\log Y<4\lambda^2/1.31+0.071<4\lambda^2$.

The definition of $Y$ gives $t<Y$. To bound $q$ we use $2n(q-K)\leqslant 2nq/(u+1)<q/2$ if $q>0$, by \eqref{pre}, and $|A|/B<\sqrt{(t^2+1)/8}$ by $U>0$. Thus
\[
 q/2\leqslant q-2n(q-K)=ct-2nt/B+A/B<ct+t+1 .
\]
Hence $q<2(c+1)(t+1)<uY$. For both choices of $x$, $x<u^3Y$, since $t<Y$ and $N<u$. Consequently
\[
 \log x<3\lambda+4\lambda^2<u\lambda .
\]
Yet $r\geqslant N+u$ would give $x\geqslant (u+1)^u$ by (F1). Thus both indices equal $N$. If $b=1$, the two terms and their predecessors coincide, giving $K=\ell$ in contradiction to $K=\ell+p+1$.
\end{proof}

\section{Proof of Theorem~\ref{thm:power}}\label{proof}

Fix $b\geqslant2$. We first determine the only possible values of $q,t,p,\ell$ in a witness. For these values we prove $U>0\iff c=b^n$. For the converse we must also show that, on every true instance, the two inequalities on $m$ have a common solution.

\subsection*{The four Lucas unknowns}
For $r\geqslant 0$ put
\[
 Q_r(s)=\frac{s_{r+1}(2+su)-r-1}{u}
       =\sum_{j=1}^r\binom{r+j+1}{2j+1}s^j u^{j-1},
 \qquad Q_{-1}(s)=Q_{-2}(s)=0 .
\]
Indeed, the recurrence gives the generating function
\[
 \sum_{r\geqslant0}s_{r+1}(2+su)z^r
 =\frac1{(1-z)^2-suz}
 =\sum_{j\geqslant0}\frac{(su)^jz^j}{(1-z)^{2j+2}} .
\]
The term $j=0$ contributes $r+1$ to the coefficient of $z^r$. By \Lem{bounds} and the recurrence,
\[
 q=Q_n(b),\quad q-K=Q_{n-1}(b),\quad
 t=Q_n(1),\quad T_1=Q_{n-1}(1),\quad T_2=Q_{n-2}(1).
\]
Conversely put $\Delta_n(s)=Q_n(s)-Q_{n-1}(s)$. Pascal's identity gives nonnegative coefficients for $\Delta_n$, so $K=\Delta_n(b)\geqslant \Delta_n(1)=\ell\geqslant0$ and $p=K-\ell+b-2\geqslant0$. These choices satisfy \eqref{first} and \eqref{second} by \eqref{eq:form}.

\subsection*{Recognizing the power}
When $n=0$, both $q$ and $t$ vanish, so $A$ alone cannot distinguish the possible values of $c$. The square $(c-1-n(b-1))^2$ in $U$ gives $U/B^2=1-(c-1)^2$. For $n=1$, $q=b,\ t=1$, and
\[
 U/B^2=2-(c-b)^2-8(b-c+2/B)^2 .
\]
If $n=1$ and $c\ne b$, then $|b-c+2/B|\geqslant1-2/B>1/2$. Thus $U>0$ is equivalent to $c=b^n$ in both cases. In either case, when the equality holds, $2048\leqslant \mathcal{R}\leqslant 4096$.

Suppose $n\geqslant 2$. Write $c_*=b^n,\ \omega=2n/u<2/B$ and $\eta=\omega/b$. The two leading terms of $Q_n(s)$ give a lower bound, while (F1) supplies an upper bound. For $s=1,b$ we obtain
\[
 1+\omega/s\leqslant \frac{Q_n(s)}{s^nu^{n-1}}
 \leqslant e^{\omega/s}\leqslant 1+\omega/s+(\omega/s)^2 .
\]
The last inequality follows from the exponential series for $0\leqslant \omega/s\leqslant 1$. Similarly,
\[
 1\leqslant \frac{Q_{n-1}(b)}{b^{n-1}u^{n-2}}\leqslant e^\eta\leqslant 1+2\eta.
\]
Since $q-K$ has leading term $b^{n-1}u^{n-2}$, subtracting $2n(q-K)$ from $q$ cancels $2nb^{n-1}u^{n-2}$. More precisely, with $D_0=t/u^{n-1}$,
\[
 \frac{q-2n(q-K)}{c_*u^{n-1}}=1+\mu,\qquad
 -2\eta^2\leqslant \mu\leqslant \eta^2,\qquad D_0=1+\omega+\kappa,\quad
 0\leqslant \kappa\leqslant \omega^2 .
\]
Put $F=(1+\mu)/D_0$. Then $F>1/2$ and
\[
 F=1-\omega+\beta,\qquad
 \beta=\frac{\mu+\omega^2-(1-\omega)\kappa}{D_0},
 \qquad |\beta|\leqslant 3\omega^2.
\]
The denominator contributes the first-order term $-\omega c_*$. The summand $2nt$ in $A$ compensates for this term at the proposed value $c$, since $2n/B-\omega c=2n(n+1)/u$. Thus
\[
 \boxed{\quad\frac{A}{Bt}=Fc_*-c+\frac{2n}{B}
 =(1-\omega)(c_*-c)+\frac{2n(n+1)}u+c_*\beta .\quad}
\]
Since $u$ depends on $c$, the remainder must be bounded without assuming $c=c_*$. If $U>0$, then $8A^2<B^2\cdot(t^2+1)$. Since $t\geqslant u$,
\[
 \frac{|A|}{Bt}<\sqrt{\frac{1+t^{-2}}8}<\frac12 .
\]
Since $F>1/2$, the first equality gives $c_*<2(c+1)$. This bound holds also if we assume $c_*=c$ directly. In either case $n(n+1)\leqslant 2\cdot2^n\leqslant 2c_*$ by induction, so
\[
 \frac{2n(n+1)}u+c_*|\beta|
 \leqslant \frac{4c_*}u+\frac{24c_*^2}{u^2}
 <\frac8B+\frac{96}{B^2}<\frac1{16}.
\]
If $c_*\ne c$, then $|(1-\omega)(c_*-c)|\geqslant 1-2/B$, incompatible with $U>0$. Conversely, if $c_*=c$, then $|A|<Bt/16$ and $0\leqslant c-1-n(b-1)\leqslant c<t/16$. Thus $U>B^2t^2/2$.

\subsection*{Existence of an admissible index}
Assume $c=b^n$. We need $W_m\geqslant t+5$ and $\rho_m<\mathcal{R}$. For $n=0,1$ only $m=2$ is admissible, since $W_2=289$ and
\[
 \rho_2=316684/289<2048<4096<5980057441/316684=\rho_3 .
\]
For $n=2$, $t=u+4,\ T_1=1,\ T_2=0$, so $\mathcal{R}>1024u^2$. For $n\geqslant 3$ both predecessors contribute to $V$. Now \eqref{pre} gives $T_1\leqslant t/u$, and the same argument one step earlier gives $T_2\leqslant T_1/u$. Since $t\geqslant u^2$,
\[
 1+T_1T_2\leqslant 1+t^2/u^3\leqslant 2t^2/u^3,\qquad \mathcal{R}>512u^3 .
\]
Take $s=2$ for $n=2$ and $s=3$ for $n\geqslant 3$. Since $u^s<\mathcal{R}$, it suffices to show that the last index with $\rho_m<u^s$ already satisfies $W_m\geqslant t+5$. Let $\sigma=\min\{m\geqslant 1:\rho_m\geqslant u^s\}$. By \eqref{ratio}, $\sigma\geqslant 3$ and $\alpha\sigma>s\lambda/2-0.80$. Hence
\[
 \log W_{\sigma-1}>
 \frac{(s\lambda/2-2.26)^2}{1.46}-0.069 .
\]
For $s=2$ the right-hand side exceeds $0.30\lambda^2>2\lambda$. For $s=3$ it exceeds $1.5\lambda^2-5\lambda$, whereas $n\leqslant \log c/\log2<1.45(\lambda-11)$. Thus in either case $\log W_{\sigma-1}>n\lambda$. Since $t+5\leqslant u^{n-1}e^\omega+5<u^n$, we can take $m=\sigma-1$.

\begin{remark}

The choice of the curve enters through this existence argument. Consider the same two inequalities $W_m\geqslant t+5$ and $\rho_m<\mathcal{R}$ on any curve satisfying (E1)--(E3) of \Sez{sec:general}, and write $\alpha=a_E$ in the normalization $\log W_m=\alpha m^2+O(1)$. This comparison does not require that the equations of \Sez{systems} can be adapted to this curve using only two abscissae.

Fix $b\geqslant2$, let $c=b^n$ with $n\geqslant3$, and put $\lambda=\log u$, so that $\lambda=n\log b+O(1)$. At the prescribed Lucas indices the estimates for the threshold, which depend only on the Lucas data, give $512u^3<\mathcal{R}<2^{15}u^3$. Since $\log\rho_m=\alpha(2m+1)+O(1)$, the inequality $\rho_m<\mathcal{R}$ implies $m\leqslant3\lambda/(2\alpha)+O(1)$ and hence
\[
 \log W_m\leqslant\frac{9\lambda^2}{4\alpha}+O(\lambda).
\]
On the other hand, $W_m\geqslant t+5>u^{n-1}$ requires
\[
 \log W_m>\frac{\lambda^2}{\log b}-O(\lambda).
\]
Thus, if $4\alpha>9\log b$, then for all sufficiently large $n$ no index satisfies both inequalities, even though $c=b^n$. A necessary asymptotic condition for this selection with a threshold of order $u^3$ to cover every base $b\geqslant2$ is therefore $4\alpha\leqslant9\log2$.

Our curve satisfies the strict inequality, since $4\alpha<5.84<9\log2$ by Proposition~\ref{arith}. The existence argument above uses it through the gap between $1.5\lambda^2$ and $1.45\lambda^2$: the former is a lower bound for $9\lambda^2/(4\alpha)$, the latter an upper bound for $\lambda^2/\log2$. The same inequality gives the growth of $\nu$ in Proposition~\ref{asymptotic}. The curve $y^2=x^3-74$ of~\cite{CO2026}, with generator $(99,985)$, does not satisfy even the weak inequality: there $4\alpha\approx18.48$ in the same normalization. On that curve, to cover the base $2$ with a threshold of order $u^s$, where $s>0$, one would require $s^2\geqslant4\alpha/\log2\approx26.7$ by the same comparison, hence $s\geqslant6$ if $s$ is an integer.
\end{remark}

\subsection*{Counting and selecting witnesses}
Put
\begin{equation}\label{ends}
 I=\min\{m\geqslant 2:W_m\geqslant t+5\},\qquad
 J=\max\{m\geqslant 2:\rho_m<\mathcal{R}\}.
\end{equation}
We have proved $I\leqslant J$. By strict increase of $W_m$ and $\rho_m$, the admissible indices are precisely $I,\ldots,J$. For each such $m$, set $Y=W_m,\ Z=W_{m+1}$. Necessarily
\[
 (a,\mathring d,\mathring e,g,h)=(Y-t-5,d_m-1,d_{m+1}-1,Z-Y-1,2048\,YU-ZV-1).
\]
These integers are nonnegative, the last because $2048\,YU>ZV$. \Lem{pair} supplies a unique $i,j$. This constructs a witness of $\mathcal{F}$ and inverts the assignment of $m$ to a witness, since $Y$ determines $m$.

By \eqref{product} at $m+1$, $P(Z,e)=YW_{m+2}$. Hence
\[
 \begin{aligned}
 w&=(P(Z,e)-Z^2)V-Z(1+h)\\
  &=YW_{m+2}V-2048\,YZU=YZV\cdot(\rho_{m+1}-\mathcal{R}).
 \end{aligned}
\]
For $m<J$ we have $\rho_{m+1}<\mathcal{R}$, so $w<0$. For $m=J$ we have $\rho_{J+1}\geqslant\mathcal{R}$, with $w=0$ in the equality case. Thus on true instances
\begin{equation}\label{count}
 \#\mathcal{F}=J-I+1,\qquad \#\mathcal{S}=1 .
\end{equation}
For $n=2$ and $b\to\infty$, $I=O(\sqrt\lambda)$ since $t=u+4$, whereas $J\geqslant \sigma-1=\lambda/\alpha+O(1)$. The number of witnesses of the first system is therefore unbounded, as asserted after Theorem~\ref{thm:power}. \hfill$\square$

\section{Consequences and comparison}\label{sec:consequences}

\begin{corollary}[{\cite{OpenAI2026}}]\label{cor:listable}
Every listable set has a singlefold Diophantine representation.
\end{corollary}
\begin{proof}
By Matiyasevich's normal form~\cite[formula~(14)]{Mat1974}, for each listable $S\subseteq\nats$ there is a polynomial $D$ with integer coefficients such that
\[
 a\in S\iff \exists\vec x,y,z\,
 [D(a,\vec x,y,z)=0\conj z=2^y],
\]
with at most one tuple $(\vec x,y,z)$ for each $a$. We replace $z=2^y$ by $\mathcal{S}$ with parameters $(2,y,z)$ and fresh unknowns. Each tuple satisfying the bracketed conditions has exactly one extension, and no other tuple has any. Summing squares gives the desired equation.
\end{proof}

More generally, replacing any finite number of exponential conditions with bases at least two in a conjunction, each time with fresh unknowns, preserves the set of solutions up to bijection under projection. Each replacement introduces twelve unknowns. This is the special case of witness transfer \cite[Theorem~8.2]{CO2026} in which the extension is unique.

\subsection*{The bases zero and one}
The restriction $b\geqslant2$ can be removed without adding unknowns if we allow a higher degree. Let $\Sigma$ be the sum of squares for either system, and let $T$ denote the sum of its unknowns other than $q$. With $0^0=1$, use
\[
 \Sigma\bigl((b-1)^2+(c-1)^2+q+T\bigr)
 \bigl(b+c(c-1)+nc+(n+c-1-q)^2+T\bigr)=0 .
\]
By Theorem~\ref{thm:power} the first factor can vanish only for $b\geqslant2$. Every summand of each of the other two factors is nonnegative over $\nats$, including $c(c-1)$. For $b=1$ the middle factor requires $c=1$ and all unknowns zero. For $b=0$ the last factor forces $T=0$, $c\in\{0,1\}$, $nc=0$ and $n+c=1+q$. Hence $(c,q)=(1,0)$ if $n=0$, and $(c,q)=(0,n-1)$ otherwise. The equation has degree fourteen and retains the respective multiplicity requirements.

\subsection*{Counting unknowns}
To compare counts of unknowns we must first expand all auxiliary predicates. For instance, the counts in~\cite[Appendix~A]{CO2021} leave a predicate $\varrho$ to be expanded, and the reduction discussed there does not ensure finite multiplicity. In the singlefold construction for $c=2^n$ of \cite[Theorem~5.5 and Appendices~A and D]{CO2026}, the count before expanding the large power is $12+60+2+5=79$. At degree five the indicated chains for the exponents $97$ and $29$ add eight and seven unknowns respectively, giving $87$ on $y^2=x^3-74$ and $86$ on the curve used here. Specializing $\mathcal{S}$ to $b=2$ leaves twelve. These counts give upper bounds for the respective constructions. The higher-rank results in~\cite{CO2026} concern a wider class of curves.

\section{The number of witnesses}\label{multiplicity}

The proof of Theorem~\ref{thm:power} is complete at this point, apart from the facts proved in Appendix~\ref{app:curve}.

In \eqref{ends} the lower endpoint is determined by the growth law $\log W_m=\alpha m^2+O(1)$, the upper by $\log\rho_m=\alpha(2m+1)+O(1)$. These two growth laws account for the square root and the linear term in the estimate below. To dispense with the Lucas terms we replace $t+5$ by $u^{n-1}$ and $\mathcal{R}$ by $2048u^s$, bounding the errors before rounding.

\begin{proposition}\label{asymptotic}
Let $b\geqslant 2,\ c=b^n,\ u=2^{16}(c+n+1),\ \lambda=\log u$, and let $\nu=\#\mathcal{F}$. For $n=0,1$ we have $\nu=1$. For $n\geqslant 2$ put
\[
 s=\begin{cases}2& n=2,\\3&n\geqslant 3,\end{cases}
 \qquad x_0=\frac{s\lambda+11\log2}{2\alpha},
 \qquad y_0=\sqrt{\frac{(n-1)\lambda}{\alpha}} .
\]
Then, uniformly in $b,n$,
\begin{equation}\label{center}
 -1.53862<\nu-(x_0-y_0)<0.53862,\qquad
 \left|\nu-(x_0-y_0-\tfrac12)\right|<1.03862 .
\end{equation}
The integer estimate
\begin{equation}\label{rounded}
 \left|\nu-\left(\lfloor x_0\rfloor-\lfloor y_0+1/2\rfloor\right)\right|\leqslant 1
\end{equation}
is sharp. Moreover, if
\begin{equation}\label{distances}
 \operatorname{dist}(x_0-1/2,\mathbb{Z})\geqslant 0.03482,\qquad
 \operatorname{dist}(y_0,\mathbb{Z})\geqslant 0.00380,
\end{equation}
then
\begin{equation}\label{exact}
 \nu=\lfloor x_0-1/2\rfloor-\lfloor y_0\rfloor .
\end{equation}
We have $\nu=\Theta(\log u)$ uniformly for $n\geqslant 2$. For fixed $b$, as $n\to\infty$,
\begin{equation}
 \nu=\left(\frac{3\log b}{2\alpha}-\sqrt{\frac{\log b}{\alpha}}\right)n+O_b(1).
\end{equation}
\end{proposition}

\begin{proof}
The cases $n=0,1$ were settled in \Sez{proof}. Assume $n\geqslant 2$.

\emph{The two thresholds.} Write $\mathcal{T}=t+5,\ \mathcal{T}_0=u^{n-1},\ \mathcal{R}_0=2048u^s$. We claim that
\begin{equation}\label{logs}
 0\leqslant \log(\mathcal{T}/\mathcal{T}_0)<0.000020,\qquad |\log(\mathcal{R}/\mathcal{R}_0)|<0.000020.
\end{equation}
Indeed, $u\geqslant 7B$ and $n/u\leqslant 2/(7B)$, since $5n\leqslant 2c+2$ as is seen by induction for $c=2^n$. For $r\geqslant 1$ the leading term of $Q_r(1)$ and (F1) give
\[
 1\leqslant Q_r(1)/u^{r-1}\leqslant e^{2r/u}.
\]
Hence $\log(\mathcal{T}/\mathcal{T}_0)\leqslant 2n/u+5/u\leqslant 9/(7B)$. With $b^n=c$ the remainder estimate in \Sez{proof} gives
\[
 |A|/(Bt)\leqslant 4c/u+24c^2/u^2<4/B+24/B^2 .
\]
Since $t\geqslant u$ and $0\leqslant c-1-n(b-1)\leqslant c$,
\[
 \left|\frac{U}{B^2t^2}-1\right|
 <2/B^2+8(4/B+24/B^2)^2<4\cdot10^{-8}.
\]
Thus the absolute value of the logarithm of this ratio is less than $10^{-7}$. For $n=2$, $T_1=1,\ T_2=0$, whereas for $n\geqslant 3$, $T_1T_2\geqslant u^{2n-5}\geqslant u$. Putting $V_0=u^{2n-2-s}$ we have in both cases
\[
 0\leqslant \log\frac{1+T_1T_2}{V_0}\leqslant \frac{4n}{u}+\frac1u,\qquad
 0\leqslant \log\frac{t^2}{\mathcal{T}_0^2}\leqslant \frac{4n}{u}.
\]
Since $\mathcal{R}_0=2048\mathcal{T}_0^2/V_0$, the two logarithms enter with opposite signs. Thus $|\log(\mathcal{R}/\mathcal{R}_0)|<10^{-7}+9/(7B)<0.00001972<0.000020$.

\emph{The endpoints.} We prove \eqref{center}--\eqref{exact} also when $x_0,y_0$ are replaced independently by
\[
 X\in\{x_0,(\log \mathcal{R})/(2\alpha)\},\qquad
 Y'\in\{y_0,\sqrt{(\log \mathcal{T})/\alpha}\}.
\]
Put $k_0=0.03482,\ h_0=0.00380$. In Appendix~\ref{app:curve} we show by grouping duplications in pairs that
\begin{equation}\label{fine}
 -0.0416<\varepsilon_m<0.0566,\quad
 |\varepsilon_{m+1}-\varepsilon_m|<0.098127,\quad
 1.40937<\alpha<1.40951 .
\end{equation}
By $\rho_J<\mathcal{R}\leqslant \rho_{J+1}$ and $\log\rho_m=(2m+1)\alpha+\varepsilon_{m+1}-\varepsilon_m$, \eqref{logs} and \eqref{fine} yield
\[
 X-\tfrac32-k_0<J<X-\tfrac12+k_0,\qquad
 \frac{0.098127+0.000020}{2\cdot1.40937}<k_0.
\]
Indeed $2\cdot1.40937\,k_0=0.0981485268>0.098147$. Thus the lower bound for $J$ is strict even if $\mathcal{R}=\rho_{J+1}$.

By the proof of \eqref{logs}, $u\geqslant7B$. Hence $\mathcal{T}\geqslant u+5>316684=W_3$, so $I\geqslant4$. For $m=3,4,5$, substitution of $W_m$ and the bounds for $\alpha$ gives $|\varepsilon_m|<0.020,0.041,0.053$, respectively. These comparisons use the rational bounds for logarithms at the end of Appendix~\ref{app:curve}. For $m\geqslant6$ use \eqref{fine} directly. In each case
\[
 |\varepsilon_m|+0.000020<1.40937h_0(2m-h_0).
\]
From $W_{I-1}<\mathcal{T}\leqslant W_I$ and \eqref{logs} we get
\[
 \alpha(I-1-h_0)^2<\alpha (Y')^2<\alpha(I+h_0)^2,\qquad
 Y'-h_0<I<Y'+1+h_0 .
\]
Now \eqref{center} follows from \eqref{count} and $k_0+h_0=0.03862$. With $p_0=\lfloor X\rfloor$ and $r_0=\lfloor Y'+1/2\rfloor$, integrality gives $J\in\{p_0-1,p_0\}$ and $I\in\{r_0,r_0+1\}$, whence \eqref{rounded}.

For the exact count let $J_0=\lfloor X-1/2\rfloor$, $I_0=\lfloor Y'\rfloor$. Assume \eqref{distances} for $X,Y'$ in place of $x_0,y_0$. For the stated criterion it suffices to take $X=x_0,\ Y'=y_0$. We have
\[
 J_0+k_0\leqslant X-1/2\leqslant J_0+1-k_0,\qquad
 I_0+h_0\leqslant Y'\leqslant I_0+1-h_0 .
\]
The open intervals obtained above give $J_0-1<J<J_0+1$ and $I_0<I<I_0+2$. Thus $J=J_0,\ I=I_0+1$, proving \eqref{exact}.

Formula~\eqref{rounded} bounds the error on every true instance with $n\geqslant2$. Formula~\eqref{exact} follows by determining the two endpoints separately under the distance conditions~\eqref{distances}.

\emph{Sharpness.} The examples with $b=2$ in Table~\ref{tab:sharpness} realize both extreme errors in~\eqref{rounded}. Cross multiplication in \eqref{ends} determines $I,J$. The bounds in \eqref{logs} and \eqref{fine} give the same $p_0,r_0$ for all four choices of $X,Y'$.
\begin{table}[!htbp]
\centering
\begin{tabular}{@{}rrrrrrrr@{}}
\toprule
$n$&$c$&$I$&$J$&$\nu$&$p_0$&$r_0$&$\nu-(p_0-r_0)$\\
\midrule
2&4&4&11&8&11&3&0\\
3&8&5&16&12&17&4&$-1$\\
10&1024&11&21&11&21&11&$1$\\
\bottomrule
\end{tabular}
\caption{Examples attaining the extreme integer errors in \eqref{rounded} ($b=2$).}
\label{tab:sharpness}
\end{table}

\emph{Growth.} For $n\geqslant 3$, $n\log2<\lambda$ and
\[
 x_0-y_0\geqslant \left(\frac{3}{2\alpha}
             -\frac1{\sqrt{\alpha\log2}}\right)\lambda .
\]
The coefficient is positive since $4\alpha<9\log2$. For $n=2$, $\nu=\lambda/\alpha-\sqrt{\lambda/\alpha}+O(1)$. The uniform upper bound follows from \eqref{center}. For fixed $b$ substitute $\lambda=n\log b+16\log2+O(1)$ in that estimate.
\end{proof}

\section{Exponentiation from a cutoff relation}\label{sec:cutoff}

This section and the next together give a second proof that exponentiation, and hence every listable set, has a singlefold representation. It follows the traditional scheme, in which the power is recovered from the quotient of two Lucas or Pell terms of the same index~\cite{Mat1974,MR1975}, \cite[\Sec{2.4}]{Mat1993}, here by integer division, while the indices are constrained by a separate upper bound, as in~\cite{Mat1974,OpenAI2026,CO2026}. The bound is a cap obtained by a direct selection of the index (Theorem~\ref{general-cap}), and the scale has total degree $\ell+2$ instead of one.

The proof of Theorem~\ref{thm:power} requires an upper estimate for every admissible index and a lower estimate for just one. The same distinction underlies the following reduction. Here a relation $\cut(u,v)$ supplies bounds $v$ independently of the Lucas terms, and (F3) recovers the power by integer division. This independence explains why Theorem~\ref{thm:power} falls outside the scope of Theorem~\ref{thm:cutoff}. The threshold $\mathcal{R}$ of Theorem~\ref{thm:power} depends on the corrected comparison itself. The notation $u,f_1,f_2$ is local to this section.

\begin{definition}
A \emph{cutoff relation} is a Diophantine relation $\cut\subseteq\{u\in\nats:u\geqslant3\}\times\nats$ for which there are a real $\delta>0$ and an integer $u_0\geqslant3$ such that
\begin{description}[leftmargin=3.2em,labelwidth=2.6em]
  \item[(C1)] $\cut(u,v)$ implies $v<(u-1)^{u-3}$;
  \item[(C2)] for every $u\geqslant u_0$ there is $v$ with $\cut(u,v)\conj v>u^{\delta\log u}$.
\end{description}
\end{definition}

Cutoff relations are a variant of Julia Robinson's relations of exponential growth~\cite{Robinson1952}, \cite[Exercises~2.8--2.9]{Mat1993}: (C2) asks for a large value at every $u\geqslant u_0$, not only for some $u$ for each exponent.

A \emph{cap} is a cutoff relation $\cut$ which is the graph of a partial function and admits a singlefold representation. For $u\geqslant u_0$ the function is necessarily defined. In general, (C1) allows only finitely many values of $v$ for each $u$, but there may be infinitely many witnesses for one and the same value. Appendix~\ref{app:classical} gives an example. The distinction concerns the chosen representation of $\cut$, whereas (C1) and (C2) concern the relation itself.

Let $D(u,v,\vec z)=0$ be a Diophantine representation of $\cut$. For $u,f\in\nats$, put
\[
 \mathcal{W}_D(u,f)=
 \{(v,\vec z):D(u,v,\vec z)=0,\ v>f\}.
\]
For a suitable $f$, the cardinality of this set is precisely the number of witnesses for the power equation. The following theorem adapts the transfer argument of~\cite[Theorem~8.2]{CO2026}.

\begin{theorem}[Exponentiation from a cutoff]\label{thm:cutoff}
Let $\cut$ be a cutoff relation with constants $\delta,u_0$. Fix an integer $\ell>1/(\delta\log2)$. For $b,n,c\in\nats$ with $b\geqslant2$, $c=b^n$ holds if and only if for some $u,v,f_1,h_1,f_2,h_2,q_1,q_2\in\nats$
\begin{equation}\label{eq:sys}
\begin{gathered}
  u=(c+1)^\ell(n+1)(b+1)+u_0\conj \cut(u,v)\conj{}\\
  f_1^2-bu\,f_1(f_1-h_1)+(f_1-h_1)^2=1\conj
  f_2^2-u\,f_2(f_2-h_2)+(f_2-h_2)^2=1\conj{}\\
  f_1=n+1+(bu-2)\,q_1<v\conj f_2=n+1+(u-2)\,q_2<v\conj c=f_1\Div f_2 .
\end{gathered}
\end{equation}

Represent $\cut$ by $D(u,v,\vec z)=0$, write division as $f_1=cf_2+r$ with $r<f_2$, and introduce a fresh nonnegative slack for each strict inequality. If $c=b^n$, projection onto $(v,\vec z)$ induces a bijection between the witnesses of \eqref{eq:sys} so obtained and
\[
 \mathcal{W}_D\bigl(u,s_{n+1}(bu)\bigr),\qquad
 u=(c+1)^\ell(n+1)(b+1)+u_0 .
\]
\end{theorem}

\begin{proof}
From the scale equation, $u-1>n(c+1)$ and $n+1\leqslant u-3$ (as $b+1\geqslant3$, $\ell\geqslant1$ and $u_0\geqslant3$).

Suppose first that \eqref{eq:sys} holds. Both $f_1$ and $f_2$ are at least $n+1$, so \Lem{lem:vieta} gives $f_1=s_i(bu)$ and $f_2=s_j(u)$ for some $i,j\geqslant1$. By (F2),
\[
 i\equiv n+1\pmod{bu-2},\qquad j\equiv n+1\pmod{u-2}.
\]
Neither index can reach $u-2$. Indeed, for either parameter $a\in\{bu,u\}$, (F1) and (C1) give
\[
 s_{u-2}(a)\geqslant(a-1)^{u-3}\geqslant(u-1)^{u-3}>v,
\]
whereas both terms are less than $v$. Thus $i,j,n+1$ belong to $[1,u-3]$, an interval on which reduction modulo either modulus is injective. Consequently $i=j=n+1$, and (F3) gives $c=b^n$.

Conversely, suppose that $c=b^n$. With $u$ given by the scale equation, choose $v$ as in (C2). For the two terms of index $n+1$, \Lem{lem:vieta} supplies $h_1,h_2$, and (F3) gives the required integer quotient. The congruences (F2) determine $q_1,q_2$, which are nonnegative since a strictly increasing sequence of integers starting at zero has its term of index $n+1$ at least $n+1$. It remains to show that $f_1,f_2<v$. By (F1), $f_i\leqslant (bu)^n=c\,u^n$. Put $\lambda=\log u$. Since $c=b^n$ and $b+1\geqslant3$,
\[
  \ell n\log2\leqslant\ell\log c\leqslant \lambda-\log(3(n+1)).
\]
Consequently
\[
\begin{aligned}
 \ell\log2\,\log f_i
 &\leqslant \ell n\log2\,\lambda+\ell\log c\,\log2\\
 &\leqslant \lambda^2-\lambda\log(3(n+1))+\lambda\log2<\lambda^2.
\end{aligned}
\]
Thus $\log f_i<\delta \lambda^2<\log v$, also for $n=0$.

For the last assertion, fix $(v,\vec z)$ in the indicated set. By the comparison of ratios in (F3), $s_{n+1}(u)\leqslant s_{n+1}(bu)<v$. The terms of index $n+1$ therefore furnish an extension. Conversely, we have seen that in any extension the indices are $n+1$. This fixes the terms, their differences from their predecessors and the two congruence quotients. The slacks $v-f_i-1$, the remainder $r=f_1-cf_2$ and $f_2-r-1$ are then determined. Thus each pair extends uniquely.
\end{proof}

\begin{corollary}\label{cor:transfer}
If $D$ is finite-fold, so is the representation of exponentiation in Theorem~\ref{thm:cutoff}. If $\cut$ is a cap and $D$ is singlefold, the representation is singlefold.
\end{corollary}
\begin{proof}
By (C1) the union over $v$ of the finite sets of witnesses for $(u,v)$ is finite for fixed $u$. On a true instance the set in the theorem is nonempty by (C2) and the estimate for the Lucas terms. In the case of a cap with the indicated representation it contains at most one pair.
\end{proof}

\begin{remark}
The congruences and the division alone allow spurious solutions. For instance, take $b=2$, $n=c=0$ and $u=3+u_0$. Then $f_1=1$ and $f_2=s_{u-1}(u)$ satisfy the congruences, since $u-1\equiv1\pmod{u-2}$, and $f_1\Div f_2=0$. Thus, on omitting $\cut(u,v)$ and the two upper bounds in \eqref{eq:sys}, we would admit $2^0=0$. For the role of growth conditions in the Diophantine definition of exponentiation, see~\cite{Robinson1952,Mat1970}.
\end{remark}

\subsection*{The choice of scale}
The scale in~\eqref{eq:sys} has total degree $\ell+2$. The proof uses the scale only to secure the two inequalities
\[
 n+1\leqslant u-3,\qquad u-1>n(c+1)
\]
and, on true instances, to make the lower bound in (C2) exceed both Lucas terms, with $u\geqslant u_0$. For the reduction of Theorem~\ref{thm:cutoff}, with $\delta=0.30,\ u_0=1314$, the quintic scale
\[
 u=1024(c+1)^5+(b+1)(n+1)(c+1)+289
\]
suffices. The linear scale in \Sez{systems} serves a different purpose. The product in the second summand ensures both inequalities. On true instances $\lambda=\log u>5\log c+10\log2$, so $n\lambda+\log c\leqslant (\lambda/\log2+1)\log c<0.30\lambda^2$. By (F1) this bounds the logarithms of both terms from above.

\subsection*{Comparison with the Pell construction}
For $a\geqslant2$ the $i$-th Pell ordinate $y_i(a)$ of $x^2-(a^2-1)y^2=1$ is $s_i(2a)$. In \cite[(16)--(20)]{OpenAI2026} the parameters are $bu,u$, whereas in~\cite[(25)]{CO2026} they are $bu+1,u$. For variable $b$ the equation
\[
 x^2-\bigl((bu)^2-1\bigr)f_1^2=1
\]
has degree six. Its counterpart in~\eqref{eq:sys} has degree four with $h_1$ in place of $x$. One can also lower the degree of the Pell equation to four by introducing $t=bu$. For fixed $b$ the displayed equation already has degree four.

The sufficient condition $\ell>3/(\delta\log2)$ in \cite[(15)]{OpenAI2026} comes from the bound $(2bu)^n\leqslant u^{3n}$.

The estimate $(2bu)^n\leqslant c^2u^n$ on true instances allows us to use the smaller exponent of Theorem~\ref{thm:cutoff} with the same Pell parameters.

\begin{proposition}\label{pell}
In \eqref{eq:sys} replace the two quadratic forms by
\[
 x_i^2-(a_i^2-1)f_i^2=1,\qquad a_1=bu,\quad a_2=u,
\]
with $x_i\in\nats$ in place of $h_i$, and replace the congruence equations by $f_i=n+1+(a_i-1)q_i$, retaining $f_i<v$ for $i=1,2$. Under the hypotheses of Theorem~\ref{thm:cutoff} its conclusions hold with $s_{n+1}(2bu)$ in place of $s_{n+1}(bu)$.
\end{proposition}
\begin{proof}
For $a\geqslant2$, the positive ordinates are precisely $s_j(2a)$, $j\geqslant1$. Indeed, for a solution with $f>0$, put $z=af-x$. Since $x^2=(a^2-1)f^2+1$, we have $0\leqslant z<f$, and $f^2-2afz+z^2=1$. Apply \Lem{lem:vieta}. Conversely, $x=af-s_{j-1}(2a)$ is the unique nonnegative abscissa for $f=s_j(2a)$.

The congruence equations give $f_i\geqslant n+1$, thus excluding the zero ordinate. By (F1) and (C1) neither index can reach $u$, since $(2u-1)^{u-1}>(u-1)^{u-3}$. By (F2), $s_j(2a)\equiv j$ modulo $a-1$. Each modulus is at least $u-1$, hence reduction is injective on $[1,u-1]$. Both indices are $n+1$, and (F3) applies with parameter $2u$.

Conversely, if $c=b^n$ and $n\geqslant1$, both intended ordinates are at most $(2bu)^n\leqslant c^2u^n$. With $\lambda=\log u$, the estimate in the proof of Theorem~\ref{thm:cutoff} becomes
\[
 \ell\log2\,\log f_i
 \leqslant \lambda^2-\lambda\log(3(n+1))+2\lambda\log2<\lambda^2,
\]
since $3(n+1)>4$. For $n=0$ both ordinates are $1$. The comparison in (F3) again identifies the larger term, and uniqueness of $x_i$ gives the same bijection.
\end{proof}

The saving in $\ell$ also holds under the original upper bound $v<u^u$ of~\cite[(14)]{OpenAI2026} for $u\geqslant4$. Indeed, in the proof of Proposition~\ref{pell} the upper bound is used only to exclude indices at least $u$, and
\[
 (2u-1)^{u-1}\geqslant u^{u-1}(7/4)^{u-1}>u^u .
\]
The last inequality holds at $u=4$, and the ratio $(7/4)^{u-1}/u$ increases thereafter. Thus the improvement does not depend on the more restrictive upper bound in (C1).

\section{Cutoffs from elliptic curves}\label{sec:general}

We give conditions on an elliptic curve under which ratios of consecutive numerators select a unique bound of the required size. A separate question is whether two abscissae in lowest terms suffice to test the selection. For the curve of \Sez{points} the answer rests on the primitivity argument in \Lem{pair}, which yields \eqref{product}.

Let $E$ be a nonsingular curve $y^2=x^3+Ax+B$ with $A,B\in\ints$. We use the following hypotheses.
\begin{description}[leftmargin=3.2em,labelwidth=2.6em]
  \item[(E1)] (\emph{rank one, no torsion}) $E(\rats)$ is infinite cyclic, generated by an affine point $\GG=(\gamma,\gamma')$ with $\gamma,\gamma'\in\ints$.
  \item[(E2)] (\emph{abscissae above $1$}) every affine $P\in E(\rats)$ has $x(P)>1$.
  \item[(E3)] (\emph{quadratic heights}) Write $x(P)=N/d$ in lowest terms with $d>0$, and put $W(P)=N$, $W_k=W(k\GG)$ for $k\neq0$, $W_0=1$. Then $\log W_k=a_E\,k^2+\varepsilon_k$ for all $k\geqslant0$, where $a_E>0$ and all $\varepsilon_k$ lie in an interval $[\varepsilon_-,\varepsilon_+]$ of width $c_E=\varepsilon_+-\varepsilon_-<a_E$.
\end{description}

By (E2), $W(P)=\max(|N|,d)$. Thus $a_E$ is the canonical height of $\GG$ in the normalization of Appendix~\ref{app:curve}. The boundedness of the errors follows from the comparison with the logarithmic height~\cite[Chapter~VIII, \Sec{9}]{Silverman2009}. The restriction on their range is an additional hypothesis. Since $W_0=1$, this range contains zero. We have $W_{-k}=W_k$ and, for $k\geqslant0$,
\begin{equation}\label{general-ratios}
 \rho_k=W_{k+1}/W_k,\qquad
 \bigl|\log\rho_k-a_E(2k+1)\bigr|\leqslant c_E.
\end{equation}
In particular $\rho_0>1$ and $\log\rho_{k+1}-\log\rho_k\geqslant2(a_E-c_E)>0$.

\subsection*{Representing points and comparisons}
To count witnesses for conditions on rational points over $\nats$, we represent a rational number by $(p-q)/d$, where $p,q\in\nats$, $pq=0$, $d=1+\mathring d$, $\mathring d\in\nats$, and $\gcd(p+q,d)=1$. This last condition is imposed by \Lem{cop} with $C=p+q+d$ and $M=d$, so that the lemma applies also to zero. The representation of each rational number is unique, including the two unknowns in the coprimality equation. In particular zero has $p=q=\mathring d=0$. For an abscissa, (E2) gives $W=p$.

We clear denominators in equalities between rational expressions once the denominators are known to be nonzero. A restriction $t\ne0$ on an integer expression is written $t^2=1+h$, and a strict inequality $t>0$ as $t=1+h$, in each case with a fresh $h\in\nats$. For a point $R=(x,y)$ with $x\ne\gamma$, the abscissae of $R+\GG$ and $R-\GG$ are
\[
  \left(\frac{y-\gamma'}{x-\gamma}\right)^2-x-\gamma,
  \qquad
  \left(\frac{y+\gamma'}{x-\gamma}\right)^2-x-\gamma .
\]
They therefore have uniquely determined reduced representations. The same is true of the abscissa of $2R$, obtained with the slope $(3x^2+A)/(2y)$, since (E1) excludes $y=0$. Thus the use of these coordinates and comparisons preserves the number of choices of the original points.

\begin{theorem}\label{general-cap}
Assume (E1)--(E3). There is an integer $U\geqslant3$ such that for $u\geqslant U$ the following two relations, restricted to this domain, are cutoff relations:
\begin{align}
 &v=W_m,\quad m\geqslant2,\quad \rho_m\leqslant u^2,
       \label{multi}\\
 &v=W_m,\quad m\geqslant2,\quad \rho_{m-1}<u^2\leqslant\rho_m.
       \label{unique}
\end{align}
In each line the index is existentially quantified. Both relations admit singlefold representations in the parameters $u,v$. The second is a cap. For either relation, if $V_{\max}(u)$ is the largest admissible value, then
\[
 \log V_{\max}(u)=\frac{(\log u)^2}{a_E}+O(\log u).
\]
In particular every $0<\delta<1/a_E$ is admissible in (C2) for a suitable $u_0$.
\end{theorem}

\begin{proof}
To express the conditions without an index variable, take an affine point $R$ with $x(R)\ne\gamma$ and require $W(R+\GG)>W(R)=v$. By (E1), $R=m\GG$ with $|m|\geqslant2$. The strict increase of $W_j$ for $j\geqslant0$ excludes $m<0$, and $v$ determines the remaining index. For~\eqref{multi} require $W(R+\GG)\leqslant u^2v$. For~\eqref{unique} require
\[
 v<u^2W(R-\GG),\qquad u^2v\leqslant W(R+\GG).
\]
With the general coding of rationals given above, each admissible $(u,v)$ thus has exactly one witness. The counts in Theorem~\ref{thm:power} require the particular representation of \Sez{systems}. The domain restriction can be imposed by $u=U+h$ with $h\in\nats$.

Choose $U$ initially so that $U^2>\rho_2$. For $u\geqslant U$ let $\sigma$ be the least index with $\rho_\sigma\geqslant u^2$. Then $\sigma\geqslant3$ and \eqref{unique} selects precisely $\sigma$. The largest index in \eqref{multi} is $\sigma-1$, except that it is $\sigma$ when $\rho_\sigma=u^2$. By~\eqref{general-ratios},
\[
 |a_E\sigma-\log u|\leqslant (a_E+c_E)/2 .
\]
Consequently both $W_\sigma$ and $W_{\sigma-1}$ have logarithm $(\log u)^2/a_E+O(\log u)$. This proves the asserted estimate. Since $(\log u)^2=o((u-3)\log(u-1))$, increasing $U$ if necessary gives (C1) for every admissible value. The same estimate for the largest value gives (C2).
\end{proof}

For the curve of Theorem~\ref{thm:power} we may take $a_E=\alpha$ and use the interval $[-0.069,0.071]$ of width $0.140$ by Proposition~\ref{arith}. This interval contains $\varepsilon_0=0$. Here $U=u_0=1314$ and $\delta=0.30$ suffice. Indeed, with $\lambda=\log u>7$, \eqref{ratio} gives $|\alpha\sigma-\lambda|<0.80$. Consequently
\[
 \log W_\sigma<(\lambda+0.80)^2/1.31+0.071
 <\lambda^2<(u-3)\log(u-1),
\]
and $\log W_{\sigma-1}>(\lambda-2.26)^2/1.46-0.069>0.30\lambda^2$.

By Corollary~\ref{cor:transfer}, the cap~\eqref{unique} on this curve, with the quintic scale of \Sez{sec:cutoff}, gives a singlefold representation of exponentiation that does not depend on Theorem~\ref{thm:power}.

\appendix
\section{The curve \texorpdfstring{$y^2=x^3-15x+21$}{y\^{}2=x\^{}3-15x+21}}\label{app:curve}

In proving Proposition~\ref{arith} we write $E=\mathcal{E}$ and use $y$ for the ordinate. Let $r_1<r_2<r_3$ be the roots of $x^3-15x+21$, lying respectively in $(-5,-4),(1,2),(2.6,3)$. The bounded real component, or egg, lies over $[r_1,r_2]$. For an affine rational point $P$, write $W(P)$ for the numerator of $x(P)$ in lowest terms with positive denominator. Set $W_0=1$ for convenience.

Let $f(x)=x^3-15x+21$, let $\theta$ be a root of $f$, and $K=\rats(\theta)$. The discriminant of $f$ is $1593=3^3\cdot59$, and that of $E$ is $16\cdot1593=2^4\cdot3^3\cdot59$. Thus $E$ has good reduction at every prime other than $2,3,59$.

\paragraph{Torsion.} The rational roots of $f$ would divide $21$, and none of $\pm1,\pm3,\pm7,\pm21$ is a root. Thus $E(\rats)$ has no point of order~$2$. Reduction modulo a prime $p$ of good reduction is injective on rational torsion of order prime to $p$ \cite[Proposition~VII.3.1]{Silverman2009}. Modulo $5$ the curve has $6$ points, modulo $7$ it has $8$. Hence the rational torsion has order dividing $2$, and it is trivial.

\paragraph{The bounded component and the rank.}
\begin{proposition}\label{prop:egg}
No rational point of $E$ lies on the egg. Hence every affine $P\in E(\rats)$ has $x(P)>r_3$. Moreover $E(\rats)$ has rank one.
\end{proposition}

\begin{proof}
We use the usual $2$-descent map \cite[Chapter~X, \Sec{1}]{Silverman2009}, \cite{SchaeferStoll2004}. Since $f$ is irreducible, the assignment
\[
 \mathcal{O}\longmapsto 1,\qquad (x,y)\longmapsto x-\theta
\]
induces an injection of $E(\rats)/2E(\rats)$ into $K^*/K^{*2}$. We determine its image.

The index of $\ints[\theta]$ in the ring of integers of $K$ can have no prime divisor other than $3$, by the discriminant. At $3$ the polynomial is Eisenstein, so $\theta$ is a local uniformizer and the local ring of integers is $\mathbb{Z}_3[\theta]$. Thus $\mathcal{O}_K=\ints[\theta]$. Since $K$ is totally real, its Minkowski bound is $2\sqrt{1593}/9<9$. Since $f$ has no root modulo $2$, the prime $2$ is inert. It thus accounts for one principal prime ideal of norm $8$. The table lists the other prime ideals of norm at most $8$. In each row the last entry vanishes at $\theta=r$ modulo $p$ and has norm $p$, so it generates $(p,\theta-r)$.
\[
\begin{array}{ccl}
\toprule
p&r&\text{generator}\\
\midrule
3&0&3-\theta\\
5&4&-1+3\theta-\theta^2\\
7&0&7-\theta^2\\
7&1&1-\theta\\
7&6&-5+2\theta\\
\bottomrule
\end{array}
\]
Indeed, these are all the roots of $f$ modulo $3,5,7$, respectively. The norms may be checked by taking the determinant of multiplication by the indicated element in the basis $1,\theta,\theta^2$. Thus the class number is one.

Let $x=N/d$ in lowest terms, $d>0$. For each prime $p$ with $v_p(x)<0$, the curve equation gives $2v_p(y)=3v_p(x)$. Thus $d$ is a square. Hence
\[
 \operatorname{N}_{K/\rats}(N-d\theta)=d^3f(N/d)=d^3y^2
\]
is an integer square. If a prime ideal above $p$ divides $N-d\theta$, then $p\nmid d$ and the residue of $\theta$ is $N/d$ modulo $p$. Since $\mathcal{O}_K=\ints[\theta]$, this determines the prime ideal uniquely and its residue degree is one. Its exponent in $(N-d\theta)$ is therefore even. It follows by principality that $x-\theta$ represents the class of a unit of norm $1$.

Two such units are
\[
 U=25-4\theta-2\theta^2,\qquad V=\theta-2.
\]
In fact,
\[
 4-\theta=U(-8+3\theta+\theta^2)^2.
\]
In the embeddings ordered by $r_1<r_2<r_3$ their signs are $(+,+,+)$ and $(-,-,+)$, respectively. Moreover $U$ is not a square. A square root would be integral and would reduce to $1$ in $\mathcal{O}_K/(2)\cong\mathbb{F}_8$. Its square would then be $1$ modulo $4$, whereas $U\equiv1+2\theta^2\not\equiv1\pmod4$. Thus the classes of $-1,U,V$ are independent, by the norm, the signs and the preceding congruence. By Dirichlet's unit theorem they generate the units modulo squares.

Of the four classes $1,U,V,UV$ of norm $1$, only $1,U$ can occur. Indeed, the signs of $x-\theta$ are $(+,+,+)$ on the unbounded component and $(+,-,-)$ on the egg. Neither class containing $V$ has either sign pattern. Consequently the egg has no rational point, and the image consists precisely of the classes of $\mathcal{O}$ and $\GG$. Since $E(\rats)$ is finitely generated and has no $2$-torsion, its rank is one.
\end{proof}

\paragraph{Doubling without cancellation.} To estimate the height of $2P$ we need the numerator of its abscissa in lowest terms. A nontrivial common factor in the duplication formula would contribute a correction to the logarithmic height at that doubling.
\begin{lemma}\label{lem:dbl}
Let $P\in E(\rats)$ be affine, with $x(P)=N/d$ in lowest terms, $d>0$. Then
\[
  x(2P)=\frac{M}{4d\,C^2},\qquad M=N^4+30N^2d^2-168N d^3+225d^4,\quad
  C^2=N^3-15N d^2+21d^3,
\]
and the fraction is in lowest terms. Hence $W(2P)=M=W(P)^4\,z\bigl(x(P)\bigr)$, where $z(x)=1+30x^{-2}-168x^{-3}+225x^{-4}$.
\end{lemma}

\begin{proof}
The duplication formula reads $x(2P)=(x^4+30x^2-168x+225)/(4f(x))$, and $d^3f(N/d)=C^2$ is a square, as $d$ is. Since $M\equiv N^4\pmod d$, $\gcd(M,d)=1$. Let a prime $p$ divide both $M$ and $4C^2$. If $p$ is odd, then $p\nmid d$ and $N/d$ is a common root of $x^4+30x^2-168x+225$ and $f$ modulo $p$. Thus $p$ divides their resultant, which is $3^6\cdot59^2$.
\begin{itemize}
  \item $p=2$: if $d$ is odd, then $d\equiv1\pmod8$ and $C^2\equiv N^3+N+5\pmod8$, which for odd $N$ is $3$ or $7$, not a square. Thus $N$ is even and $M$ is odd. If $d$ is even, $N$ is odd and $M$ is odd again.
  \item $p=3$: $M\equiv N^4\pmod3$. If $3\mid N$, then $3\nmid d$ and $C^2$ has $3$-adic valuation exactly $1$ (only the term $21d^3$ is not divisible by $9$), which is impossible.
  \item $p=59$: the only common root modulo $59$ is $8$, where $f'(8)=177\equiv0$ and $f(8)=413=7\cdot59$. So $f(8+59t)\equiv f(8)\pmod{59^2}$ for every $59$-adic integer $t$, and $C^2=d^3f(N/d)$ would have $59$-adic valuation exactly~$1$, which is impossible.\qedhere
\end{itemize}
\end{proof}

\paragraph{Heights.} On $[r_3,\infty)$, $z$ is positive and continuous. Its derivative vanishes only at $(21+\sqrt{66})/5\approx5.82$, and $z(x)\to1$ as $x\to\infty$. Put $z_-=z(r_3)$ and $z_+=z((21+\sqrt{66})/5)$. We have
\[
 0.80960286<z_-<0.80960287,\qquad
 1.22958539<z_+<1.22958540 .
\]
These bounds follow by rational interval arithmetic. The signs of $f$ give $2.67247201791<r_3<2.67247201792$. For the interior maximum one may use $8.12403840463<\sqrt{66}<8.12403840464$, as is verified by squaring. In each interval one bounds the three inverse powers of $x$ separately, reversing the bounds for the term with negative coefficient. The resulting bounds hold throughout each enclosure and hence at the corresponding extremum. Thus $z_-\leqslant z(x)\leqslant z_+$ for $x\geqslant r_3$.

\begin{proposition}\label{prop:heights}
Let $\hat h(\mathcal{O})=0$. For affine $P\in E(\rats)$ normalize the canonical height by
\[
  \hat h(P)=\lim_{m\to\infty}4^{-m}\log\max(|N_m|,d_m),\qquad\text{where }
  x(2^mP)=N_m/d_m .
\]
Here $N_m,d_m$ refer to the point $2^mP$, and the fractions are in lowest terms with $d_m>0$. For every affine $P\in E(\rats)$,
\[
  \tfrac13\log z_-\leqslant\hat h(P)-\log W(P)\leqslant\tfrac13\log z_+ .
\]
Consequently, with $\alpha=\hat h(\GG)$ and $\varepsilon_k=\log W_k-\alpha k^2$, all $\varepsilon_k$ lie in $[\varepsilon_-,\varepsilon_+]$, where
\[
 -0.0689<\varepsilon_-=-\tfrac13\log z_+<0,\qquad
 0<\varepsilon_+=-\tfrac13\log z_-<0.0705 .
\]
The width $c_E^\ast=\frac13\log(z_+/z_-)$ is less than $0.1393$, and $1.315<\alpha<1.456$.
\end{proposition}

\begin{proof}
Our $\hat h$ is twice the canonical height in the convention of \cite[Chapter~VIII, \Sec{9}]{Silverman2009} and \cite[\Sec{3.2}, (7)--(8)]{CO2026}. In particular, for the same curve and generator, $\alpha$ here equals $2\hat h_{\mathrm{CO}}(\GG)$, where $\hat h_{\mathrm{CO}}$ denotes the height used in~\cite{CO2026}.

By Proposition~\ref{prop:egg}, every multiple $2^jP$ has abscissa $>r_3>1$, so $\max(|N_j|,d_j)=W(2^jP)$, and $z\bigl(x(2^jP)\bigr)\in[z_-,z_+]$. Taking logarithms in \Lem{lem:dbl} gives
\[
 \log W(2^{j+1}P)-4\log W(2^jP)=\log z\bigl(x(2^jP)\bigr).
\]
Multiplication by $4^{-j-1}$ and summation for $0\leqslant j<m$ make the left-hand side telescope. Thus
\[
  4^{-m}\log W(2^mP)=\log W(P)+\sum_{j<m}4^{-j-1}\log z\bigl(x(2^jP)\bigr),
\]
and the series converges, with sum in $\bigl[\frac13\log z_-,\frac13\log z_+\bigr]$, since $\sum_j4^{-j-1}=\frac13$. The left-hand side tends to $\hat h(P)$ \cite[\Sec{VIII.9}]{Silverman2009}, and $\hat h(k\GG)=k^2\alpha$. For $k=0$, $\varepsilon_0=0$ lies in the interval. Finally $\alpha=\log4-\varepsilon_1$. The numerical inequalities follow from the bounds on $z_\pm$ above. For instance, for $t=(x-1)/(x+1)$ the error in replacing $\log x$ by $2\sum_{j=0}^{31}t^{2j+1}/(2j+1)$ is at most $2|t|^{65}/(65(1-t^2))$.
\end{proof}

\noindent For $y^2=x^3-74$, the corresponding factor is $1+592/x^3\in(1,9]$, giving the error interval $[-\tfrac23\log3,0]$ by~\cite[Sec.~3.2]{CO2026}. On the bounded component of our curve the abscissa passes through zero. This explains why the exclusion of rational points on that component was needed in estimating $z$.

\paragraph{Generator and monotonicity.} Let $Q\in E(\rats)$ be affine, with $x(Q)=N/d$ in lowest terms. Then $N>r_3d>2$. If $N=3$, we would have $d=1$ and $y(Q)^2=3$. Hence $W(Q)\geqslant4$ and Proposition~\ref{prop:heights} gives $\hat h(Q)\geqslant\log4-\varepsilon_+>1.315$. Since $E(\rats)$ is torsion-free of rank one, $E(\rats)\cong\ints$. If $Q_0$ is a generator and $\GG=mQ_0$, then $m^2=\alpha/\hat h(Q_0)<1.456/1.315<2$, so $m=\pm1$, and $\GG$ generates $E(\rats)$. Finally $\log W_{k+1}-\log W_k\geqslant \alpha(2k+1)-c_E^\ast>1.31-0.14>0$ for $k\geqslant0$, so the $W_k$ increase strictly. Also $W(-P)=W(P)$ because $-P$ has the same abscissa as~$P$.

\subsection*{Two consecutive duplications}
To prove \eqref{fine}, put $z=1/x(P)$ for any affine rational point $P$. Since $F_0(8/3)<0$, we have $r_3>8/3$, so $0<z<3/8$. Write
\[
 D(z)=1+30z^2-168z^3+225z^4,\qquad
 N(z)=4z-60z^3+84z^4 .
\]
The duplication formula above gives $W(2P)=W(P)^4D(z)$ and $1/x(2P)=N(z)/D(z)$. Hence
\[
 W(4P)=W(P)^{16}F(z),\qquad
 F=D^4+30D^2N^2-168DN^3+225N^4 .
\]
We verify that
\begin{equation}
 0.428<F(z)<1.865\qquad(0\leqslant z\leqslant 3/8).
\end{equation}
For $r=0,\ldots,5$, write $F((r+y)/16)=\sum_{j=0}^{16}a_jy^j$. Its coefficients in the Bernstein basis of degree 16 are
\[
 \beta_i=\sum_{j=0}^i a_j\binom{i}{j}\big/\binom{16}{j}.
\]
Indeed, expand $y^j(y+1-y)^{16-j}$. The basis functions are nonnegative on $[0,1]$ and sum to one. Direct substitution gives the outward bounds in Table~\ref{tab:bernstein}.

\begin{table}[!htbp]
\centering
\begin{tabular}{@{}lrrrrrr@{}}
\toprule
$r$&0&1&2&3&4&5\\
\midrule
Lower bound for $1000\beta_i$&1000&1618&1794&1392&945&428\\
Upper bound for $1000\beta_i$&1619&1795&1865&1826&1393&946\\
\bottomrule
\end{tabular}
\caption{Outward bounds for the scaled Bernstein coefficients $1000\beta_i$ on the six subintervals.}
\label{tab:bernstein}
\end{table}

The upper bound for $r=2$ and the lower bound for $r=5$ are strict. Taking $P=m\GG$ and telescoping gives
\[
 \alpha m^2-\log W_m=
 \sum_{j\geqslant 0}16^{-j-1}\log F(1/x(4^jP)).
\]
Indeed $16^{-j}\log W_{4^jm}\to\alpha m^2$. The weights sum to $1/15$, giving the first inequality in \eqref{fine}. For the second, the width before rounding is $0.09812620<\log(1865/428)/15<0.09812622<0.098127$.

For the last inequality, comparison of the leading and constant coefficients in \Lem{pair} gives
\[
 W_{m+1}=\frac{16W_m^2+36W_md_m-111d_m^2}{W_{m-1}},
 \qquad d_{m+1}=\frac{(W_m-4d_m)^2}{d_{m-1}}\quad(m\geqslant 2).
\]
Starting with $(W_1,d_1)=(4,1)$ and $(W_2,d_2)=(289,100)$, these exact divisions and Proposition~\ref{arith} give
\[
 1.40937<\frac{\log W_{32}-0.071}{1024}
 <\alpha<\frac{\log W_{32}+0.069}{1024}<1.40951 .
\]
For completeness, $1443.26701604<\log W_{32}<1443.26701605$. To verify this enclosure and the logarithmic estimates in \Sez{multiplicity} by rational arithmetic, extract powers of two and, for $1\leqslant z\leqslant 2$, put $r=(z-1)/(z+1)$. Then
\[
 0\leqslant \log z-2\sum_{j=0}^{23}\frac{r^{2j+1}}{2j+1}
 \leqslant \frac{2r^{49}}{49(1-r^2)}.
\]

The upper bound follows by summing a geometric majorant for the tail. The same inequality at $z=2$ encloses $\log 2$. If $\log a\in[l_a,r_a]$ and $\log b\in[l_b,r_b]$, use $\log(a/b)\in[l_a-r_b,r_a-l_b]$.

\section{The classical Lucas construction}\label{app:classical}

Matiyasevich's construction with parameter $4$ illustrates why a unique bound may still have infinitely many witnesses.

For $m\geqslant1$, let $\mathrm{arem}(x,m)$ be the \emph{absolute remainder} of $x$ modulo $m$, i.e.\ the distance from $x$ to the nearest multiple of $m$. Then $z=\mathrm{arem}(x,m)$ if and only if $2z\leqslant m$ and $(x-z-qm)(x+z-qm)=0$ for some $q\in\nats$. Thus $\mathrm{arem}$ is Diophantine.

\begin{proposition}[Matiyasevich]\label{prop:classical}
The equality $v=s_u(4)$ holds if and only if there exist natural numbers $p,p',r,r',m,w,x,y$ satisfying
\begin{equation}\label{eq:classical}
\begin{gathered}
  p^2-4pp'+p'^2=1\conj r^2-4rr'+r'^2=1\conj r'<r\conj p^2\mid r
  \conj m=4r-2r'\conj{}\\
  w\equiv4\pmod m\conj w\equiv2\pmod p\conj w>2\conj
  x^2-wxy+y^2=1\conj{}\\
  2v<p\conj v=\mathrm{arem}(x,m)\conj u=\mathrm{arem}(x,p).
\end{gathered}
\end{equation}
\end{proposition}

\noindent This is \cite[(2.3.12)--(2.3.24)]{Mat1993} with $b=4$. His $a$ and $c$ are our $v$ and $u$, and his $u,t,s,r,v$ are our $p,p',r,r',m$.

The two absolute remainders recover a term and its index from the same integer $x$. Periodicity modulo $m$ determines the term up to sign, and the congruence modulo $p$ determines the corresponding index up to sign.

\begin{proof}
Write $s_i=s_i(4)$ and put
\[
 A=\begin{pmatrix}4&-1\\1&0\end{pmatrix}.
\]
By \Lem{lem:vieta} and symmetry, $p=s_k$ for some $k\geqslant1$, since $p>2v$. Also $r=s_\rho$, $r'=s_{\rho-1}$ with $\rho\geqslant1$, and $x=s_n(w)$ with $n\geqslant0$.

We first verify that $p^2\mid s_\rho$ if and only if $kp\mid\rho$. For $k=1$ this is immediate. Suppose $k>1$. By the recurrence, $A^i=s_i A-s_{i-1}I$ for $i\geqslant1$. Writing $\rho=tk+j$, $0\leqslant j<k$, and comparing the lower left entries modulo $p$, we get $s_\rho\equiv(-s_{k-1})^t s_j\pmod p$. Consecutive terms are relatively prime by~\eqref{eq:form}. Since $0\leqslant s_j<p$, divisibility by $p$ forces $j=0$. For $j=0$, expansion of $(pA-s_{k-1}I)^t$ modulo $p^2$ gives $s_\rho\equiv tp(-s_{k-1})^{t-1}\pmod{p^2}$, so $p^2\mid s_\rho$ precisely when $p\mid t$, since $\gcd(s_{k-1},p)=1$.

For all $k\geqslant1$ we have $m=\operatorname{tr}(A^\rho)=4s_\rho-2s_{\rho-1}$. Since $\det A=1$, the characteristic equation gives $A^{2\rho}\equiv-I\pmod m$. The lower left entry of $A^{-i}$ is $-s_i$ for $i\geqslant0$. Moreover $s_n(w)$ is a polynomial in $w$ with integer coefficients, so $x\equiv s_n\pmod m$ and $x\equiv n\pmod p$, using $s_n(2)=n$ for the recurrence at parameter $2$. Write $n=2h\rho\pm j$, $0\leqslant j\leqslant\rho$. Then $x\equiv\pm s_j\pmod m$, and $2s_j\leqslant2s_\rho<m$. Hence $v=s_j$. As $p\mid\rho$, we have $x\equiv\pm j\pmod p$. Since $2j\leqslant2v<p$, it follows that $u=j$.

Conversely, let $v=s_u$. Choose $k$ with $p=s_k>2v$, put $p'=s_{k-1}$, and take any positive multiple $\rho$ of $kp$. With $r=s_\rho$, $r'=s_{\rho-1}$ and $m=4r-2r'$ we have $p^2\mid r$ and $\gcd(m,p)\mid2$, since $\gcd(r,r')=1$. Since $4-2=2$, the two congruences for $w$ are compatible. The Chinese remainder theorem therefore supplies $w>2$ in the required residue classes. Put $x=s_u(w)$, $y=s_{u+1}(w)$. As $u\leqslant v<p/2$ and $2v<p\leqslant\rho<m$, the two absolute remainders are $v$ and $u$, respectively.
\end{proof}

\begin{corollary}\label{cor:classical}
The relation $\cut(u,v)\iff u\geqslant8\conj v=s_u(4)$ is a cutoff relation, with $\delta=1$ and $u_0=8$. Thus Theorem~\ref{thm:cutoff} applies with $\ell=2$.
\end{corollary}

\begin{proof}
By (F1) with $a=4$, $3^{u-1}\leqslant s_u(4)\leqslant4^{u-1}$.

For (C1) it suffices that $4^{u-1}<(u-1)^{u-3}$ for $u\geqslant8$. At $u=8$ this reads $16\,384<16\,807$. When $u$ grows by one, the right-hand side gains a factor larger than $u\geqslant8$, while the left-hand side gains only a factor~$4$.

For (C2) it suffices that $3^{u-1}>u^{\log u}$, i.e.\  $(u-1)\log3>(\log u)^2$. This holds at $u=3$, and the left-hand side grows faster, since $2\log u/u\leqslant2/e<\log3$.
\end{proof}

\noindent One may even take $\ell=1$ with $\delta=3/2$ and $u_0=8$. Indeed, $7\log3>\tfrac32(\log8)^2$ and $3\log u/u$ decreases for $u\geqslant8$ from a value below $\log3$.

For each $u\geqslant8$ there is a unique value of $v$, for which \eqref{eq:classical} supplies infinitely many witnesses. Indeed, one may take any index $k$ with $p=s_k(4)>2v$ and $\rho$ any positive multiple of $kp$, while $w$ ranges over a residue class. With this representation, Theorem~\ref{thm:cutoff} shows that exponentiation is Diophantine, but not that it is finite-fold Diophantine. Matiyasevich~\cite[\Sec{2.4}]{Mat1993} obtains exponentiation by integer division of two terms of the same index in such sequences, with parameters $bx+4$ and $x$.

\section{Selecting a square index}\label{app:square}

We compare the direct selection of Theorem~\ref{general-cap} with a construction in which a second point represents the square of an index \cite[Proposition~4.2]{OpenAI2026}, \cite{CO2026}. In the notation of \Sez{sec:general}, assume (E1)--(E3) and the additional condition
\begin{equation}\label{window}
 3c_E<\log\kappa<2a_E-3c_E
 \quad\text{for some integer }\kappa\geqslant2 .
\end{equation}
In particular $a_E>3c_E$. For our curve we use the interval of width $c_E=0.140$ from \Sez{sec:general}, which contains the narrower interval of width $c_E^\ast$ in Proposition~\ref{prop:heights}. Thus $\kappa=2$ is admissible, since $0.420<\log2<2\alpha-0.420$.

Let $\cut_E(u,v)$ mean that there exist affine rational points $Q,R$ of $E$, with $x(R)\ne\gamma$, satisfying
\begin{equation}\label{eq:J}
\begin{gathered}
 W(Q)\leqslant u,\qquad v=W(R),\\
 \frac1\kappa\leqslant
 \frac{W_1W(2Q)W(R)}{W(Q)^2W(R+\GG)}
 \leqslant\kappa .
\end{gathered}
\end{equation}
All the factors are positive integers. The conventions of \Sez{sec:general} give a Diophantine representation with one witness for each ordered pair $Q,R$.

\begin{lemma}\label{lem:J}
Let $k,r\in\ints$, $k\ne0$, $r\notin\{-1,0,1\}$. For $Q=k\GG$ and $R=r\GG$, the double inequality in \eqref{eq:J} holds if and only if $r=k^2$.
\end{lemma}
\begin{proof}
By (E3), extending the errors by $\varepsilon_{-i}=\varepsilon_i$,
\[
 \log\frac{W_1W_{2k}W_r}{W_k^2W_{r+1}}
 =2a_E(k^2-r)+
  \varepsilon_1+\varepsilon_{2k}+\varepsilon_r
  -2\varepsilon_k-\varepsilon_{r+1}.
\]
The error is the difference of two sums of three terms each, hence has absolute value at most $3c_E$. If $r=k^2$, the absolute value of the logarithm is less than $\log\kappa$. Otherwise it is at least $2a_E-3c_E>\log\kappa$.
\end{proof}

The factor $3$ in~\eqref{window} multiplies the \emph{width} of the error interval. For the one-sided interval $[-c_E,0]$ in~\cite[(10)--(11)]{CO2026} the same argument gives $3c_E$. For the curve used here, \cite[Appendix~D]{CO2026} takes $|\varepsilon_j|\leqslant c=0.0707$. The corresponding interval has width $2c$, so the bound there is $6c=0.4242$.

Since \Lem{lem:J} applies to signed indices, no separate inequality is needed to orient $R$. In any solution of \eqref{eq:J}, $k\ne0$ and $k^2=r\ne1$, so $|k|\geqslant2$.

\begin{proposition}\label{prop:Jgen}
Under the assumptions of this appendix, $\cut_E$ is a cutoff relation. For every $0<\delta<1/a_E$, (C2) holds for a suitable $u_0\geqslant W_2$.
\end{proposition}

\begin{proof}
Put $a=a_E$. Since $\varepsilon_0=0$, we have $|\varepsilon_i|\leqslant c_E<a/3$, whence $a>\tfrac34\log W_1=\tfrac34\log\gamma$. Suppose $\cut_E(u,v)$ holds and put $j=|k|$, where $Q=k\GG$. By \Lem{lem:J}, $j\geqslant2$ and $v=W_{j^2}$. Thus
\[
 u\geqslant W_j>\gamma^{(3j^2-1)/4},\qquad
 \frac{\log v}{\log u}<
 \frac{3j^4+1}{3j^2-1}<j^2+1 .
\]
For $j\geqslant3$, since $\gamma\geqslant2$, we have $u>2^{2j}\geqslant2(j^2+1)+3$, the latter inequality following by induction from $j=3$. As $\log u<2\log(u-1)$, this proves (C1).

For $j=2$ we have $W_2>2^{11/4}$, so $W_2\geqslant7$. Were $W_2=7$, we would have $\gamma=2$ and $x(2\GG)=7/d>1$ in lowest terms. Such a denominator is a square. Indeed, at any prime at which $x$ has negative valuation, the curve equation gives $2\operatorname{ord}_p y=3\operatorname{ord}_p x$. Thus $d=1$ or $4$. The square of the tangent slope at $\GG$ would be $7/d+4$, whereas neither $11$ nor $23/4$ is a rational square. Hence $u\geqslant8$, and
\[
 \frac{\log v}{\log u}<\frac{49}{11}
 <5\,\frac{\log7}{\log8}
 \leqslant(u-3)\frac{\log(u-1)}{\log u},
\]
since $\log(u-1)/\log u$ increases for $u\geqslant8$. This gives (C1) throughout the domain of $\cut_E$.

For (C2), given $u\geqslant W_2$, let $k$ be the largest positive index with $W_k\leqslant u$. Taking $Q=k\GG$ and $R=k^2\GG$ satisfies~\eqref{eq:J} with $v=W_{k^2}$. As $W_k\leqslant u<W_{k+1}$, we have $\log u=ak^2+O(k)$ and $\log v=ak^4+O(1)$. Thus $\log v/(\log u)^2\to1/a$ as $u\to\infty$.
\end{proof}

For every $j\geqslant2$ with $W_j\leqslant u$ we obtain one value $v=W_{j^2}$, with exactly two witnesses, corresponding to $Q=\pm j\GG$. Both the multiplicity of the values and the choice of sign can be removed by one further comparison.

\begin{corollary}
Adjoining $x(Q)\ne\gamma$ and $u<W(Q+\GG)$ to~\eqref{eq:J} gives a cap with domain $u\geqslant W_2$.
\end{corollary}
\begin{proof}
The inequalities $W(Q)\leqslant u<W(Q+\GG)$ exclude $k\leqslant-2$. They select the largest $k\geqslant2$ with $W_k\leqslant u$, which exists precisely on the stated domain. \Lem{lem:J} then fixes $R$, and the proof of (C2) above uses just this choice of $k$. Condition (C1) is inherited from $\cut_E$.
\end{proof}

The construction of this appendix selects an index $k$ of order $\sqrt{\log u}$ and returns $W_{k^2}$. In Theorem~\ref{general-cap} we select an index of order $\log u$ directly. The logarithms of the largest outputs have the same leading term. The multiplicities before selection differ.

For instance, take $n=0,\ c=1$ in \eqref{eq:sys}, so that the two Lucas terms are $1$. If $k$ is maximal with $W_k\leqslant u$, then \eqref{eq:J} gives $2(k-1)$ witnesses, of order $\sqrt{\log u}$. On the curve of \Sez{points}, \eqref{multi} gives $(\log u)/\alpha+O(1)$ witnesses when the value is quantified.

\section*{Supplementary material}
The accompanying verification archive contains scripts and their output for the polynomial identities and degrees of \Sez{systems}, the rational estimates of Appendix~\ref{app:curve}, and sample witness counts and rounding checks for Proposition~\ref{asymptotic}. The archive is available at \url{https://doi.org/10.5281/zenodo.25831292}.

\section*{Acknowledgements} OpenAI's preprint~\cite{OpenAI2026} gave fresh impetus to our
investigations into Diophantine singlefold-ness.

We benefited considerably from the assistance of OpenAI's ChatGPT
(including GPT-6.2 and GPT-6.3 Astra) and Anthropic's Claude
(Opus 5.5 and Opus 5.6) in mathematical exploration, the development
and checking of proofs, bibliographic research, and the drafting
and revision of the manuscript. These tools substantially accelerated
our progress towards the results presented here. The conception
and overall design of the study are primarily our own, and we take
full responsibility for its mathematical arguments, bibliographic
references, and exposition.

\begingroup\small
\bibliographystyle{plain}
\bibliography{diophantus2026-essential}
\endgroup
\end{document}